\documentclass[12pt, reqno]{amsart}
\usepackage{amsmath}
\usepackage{amssymb}
\usepackage{amsthm}
\usepackage{enumerate}
\usepackage[mathscr]{eucal}
\usepackage{xcolor}
\theoremstyle{plain}
\usepackage{tikz}
\usepackage{soul}

\usepackage[normalem]{ulem}
\usepackage{centernot}
\newtheorem{theorem}{Theorem}[section]
\newtheorem{lemma}[theorem]{Lemma}
\newtheorem{prop}[theorem]{Proposition}
\theoremstyle{definition}
\newtheorem{definition}[theorem]{Definition}
\newtheorem{remark}[theorem]{Remark}

\newtheorem{example}[theorem]{Example}

\newtheorem{cor}[theorem]{Corollary}
\theoremstyle{remark}
\begin{document}
	\title[Strong Birkhoff-James orthogonality  and  Daugavet property]{A study of strong Birkhoff-James orthogonality leading to a quantitative version of Daugavet property}
	
	\author[Sohel and Sain]{Shamim Sohel and Debmalya Sain}
	
%	\thanks{}
	
	\address[Sohel]{Department of Mathematics, Indian Institute of Technology Madras, Chennai- 600036,  India.}	\email{shamimsohel11@gmail.com}
		\address[Sain]{Department of Mathematics, Indian Institute of Information Technology, Raichur,  Karnataka 584135, INDIA.}	\email{saindebmalya@gmail.com}
	
	
	\maketitle

	\begin{abstract}
		We introduce a quantitative strengthening of Birkhoff-James orthogonality in Banach spaces and study its fundamental properties and applications. We first establish a functional characterization of this stronger version of orthogonality. We observe that the existence of this orthogonality relation is connected with a certain Banach-Mazur distance  problem.
			 We then derive explicit characterizations of the same in spaces of the bounded and continuous vector-valued functions and the spaces of bounded linear and compact operators.
			 
		As a principal application, we introduce the $\varepsilon$-Daugavet property and the associated Daugavet number, providing a quantitative framework for the study of the Daugavet equation. We give several characterizations of these notions and undertake a detailed
		study of the Daugavet number of $p$-sums of Banach spaces. We determine its behaviour completely for $p=1$ and $p=\infty$, while for $1<p<\infty$ we obtain two-sided estimates that are attained when the summand spaces have the Daugavet property.
	In particular, we
	construct examples of Banach spaces whose Daugavet numbers lie strictly between
	zero and one; indeed, every number in $[1/2,1)$ is attained.  Furthermore, we characterize finite-dimensional real Banach spaces with  Daugavet number zero in terms of norm-one projections. This characterization, in turn, ensures the  finite-dimensional spaces with positive Daugavet number.
	\end{abstract}

	\section{Introduction}

The concept of Birkhoff-James orthogonality is arguably the most appreciated notion of orthogonality in the context of Banach space theory. Introduced by Birkhoff \cite{B} in the setting of normed linear spaces and later studied by James \cite{J}, this notion provides a natural extension of the usual orthogonality from Hilbert spaces to arbitrary normed spaces. Over the years, considerable attention has been devoted to studying various strengthenings and approximate versions of Birkhoff-James orthogonality; see, for instance, \cite{AR,C05,C,D,DINT}. In this paper, we introduce a quantitative strengthening of Birkhoff-James orthogonality and investigate its properties and implications for the geometry of Banach spaces. The central theme of our investigation is its connection with the celebrated Daugavet property.  We recall that a Banach space  $X$ is said to have the Daugavet property if 	\[
\|I+T\|=1+\|T\|, \quad \text{	for every rank-one operator} \, \, T \, \text{on} \, X.
\]
 Exploiting this connection, we introduce and study the \emph{Daugavet number} 
  $\mathcal{D}(X)$, a quantitative version of the Daugavet property that is the main focus of this paper. We begin by recalling some standard notation and preliminary definitions.

	Let $X$ be a Banach space over the field $\mathbb K$. We denote by
	$S_X$ and $B_X$ the unit sphere and the  unit ball of $X$,
	respectively. $\mathbb{D}_\mathbb{K}$ is the closed unit disk of the field $\mathbb{K},$ i.e., $ \mathbb{D}_{\mathbb{K}}= \{ \alpha \in \mathbb{K}: |\alpha| \leq 1\}.$ 
	The spaces of all bounded and compact linear operators from $X$ into $Y$ are denoted by $\mathcal L(X,Y)$ and $\mathcal K(X,Y)$,  respectively, both endowed with the operator norm. 
	  For a non-empty convex set $A,$ an element $z \in A$ is said to be an extreme point of $ A $ if the equality $z = (1 - t)x + t y$, with $t \in (0, 1)$ and $x, y \in A,$ implies that $ x = y = z.$ The set of all extreme points of $A$ is denoted by $\operatorname{Ext}(A).$
	Given any non-zero $ x \in \mathbb{X},$ $ f \in S_{\mathbb{X}^*} $ is said to be a support functional at $x$  if $ f(x)= \|x\|.$ Let $ J(x) := \{ f \in S_{X^*}: f(x)= \|x\|\}.$ A non-zero point $x$ is said to be smooth if $J(x)$ is singleton and a space $X$ is smooth if every non-zero point of $X$ is smooth.
	   For $u\in X\setminus\{0\}$ and $x\in X$, the \emph{abstract 	numerical range} of $x$ relative to $u$ is
	 \[
	 V(X,u,x)= \{f (x): f \in J(u)\}.
	 \]
	 Since $J(u)$ is convex and weak$^*$-compact, the set $V(X,u,x)$ 	is a compact convex subset of $\mathbb K$.	We also recall the classical numerical range on $\mathcal{L}(X)$, the	algebra of bounded linear operators on $X$: for $T\in \mathcal{L}(X)$,
	 \[
	 W(T) = \{f (Tx): x\in S_X,\  f \in S_{X^*},\ f (x)=1\}.
	 \]
	 It is well-known that 	$\overline{\operatorname{conv}} W(T)=  V(\mathcal{L}(X), I, T)$, where $I$ is the identity operator on
	 $X$.
	
	An element
	$x\in X$ is said to be \emph{Birkhoff-James orthogonal} to
	$y\in X$, denoted by $x\perp_B y$, if
	\[
	\|x+\lambda y\|\geq \|x\|,
	\qquad
	\forall\,\lambda\in\mathbb K.
	\]
Birkhoff-James orthogonality is homogeneous, in the sense that  $x\perp_B y$ implies $\alpha x\perp_B\beta y$ for all scalars $\alpha,\beta\in\mathbb{K}$. However, unlike inner-product orthogonality, it is not symmetric in general; that is, $x\perp_B y$ need not imply $y\perp_B x$. An important feature of this notion, established by James \cite{J}, is its connection with the supporting functionals of the norm: $x \perp_B y$ is equivalent to the existence of $f \in J(x)$ such that $f(y)=0.$  This functional perspective provides a useful framework for understanding the geometric nature of Birkhoff-James orthogonality. For a detailed study on this orthogonality  the readers are referred to \cite{MPS}.

	We now introduce the following quantitative strengthening of Birkhoff-James orthogonality.

	\begin{definition}
		Let $\varepsilon\in[0,1]$ and $x,y\in X$. We say $x$ is
		\emph{$\varepsilon$-strong Birkhoff-James orthogonal} to $y$, written
		$x\perp_{SB}^\varepsilon y$, if
		\[
		\|x+\lambda y\| \geq \|x\| + \varepsilon\|\lambda y\|,
		\qquad \forall\,\lambda\in\mathbb K.
		\]
	\end{definition}
	Clearly, the classical Birkhoff-James orthogonality is recovered when $\varepsilon= 0$. More precisely, $ x\perp_{SB}^{0}y 	\iff x\perp_B y.$
		This stronger version of orthogonality is also homogeneous in nature, i.e., if $x \perp_{SB}^\varepsilon y$ implies $\alpha x \perp_{SB}^\varepsilon \beta y,$ for any $\alpha, \beta \in \mathbb{K}.$ 
	
	Our first main result provides a characterization of this quantitative strengthening in terms of the abstract numerical range.

\begin{theorem}
	Let $X$ be a Banach space and let $x\in X\setminus\{0\}$ and $y\in X$. Let $\varepsilon\in[0,1]$. Then the following are equivalent:
	\begin{itemize}
		\item[(i)] $x\perp_{SB}^\varepsilon y$;
		\item[(ii)] $\varepsilon\|y\|\mathbb D_{\mathbb K}\subseteq V(X,x,y)$.
	\end{itemize}
\end{theorem}

The above characterization is established in Theorem \ref{functional}.  Besides providing a functional description of \(\varepsilon\)-strong Birkhoff-James orthogonality, it allows us to relate this notion to the geometry of two-dimensional subspaces through the Banach-Mazur distance. We also obtain explicit characterizations in spaces of bounded and continuous vector-valued functions and in sequence spaces. The corresponding formulations in the spaces of bounded linear operators and compact linear operators are considered as well.

The geometric notion developed above has a natural connection with the Daugavet property, an already well-known notion in the theory of Banach spaces.
Recall that,	a Banach space $X$ is said to have the \emph{Daugavet property}  if
	\[
	\|I+T\|=1+\|T\|, \quad \text{	for every rank-one operator} \, \, T\in\mathcal L(X).
	\]
 This identity is referred to as the \emph{Daugavet equation}. In fact, the Daugavet equation holds for every weakly compact operator on a Banach space with Daugavet property,  as well as for several other classes of operators (see \cite{KSSW} ) for further results in this direction.	The property originates from the result by  I. K. Daugavet, where it was shown that every compact operator on $C[0,1]$ satisfies the Daugavet equation \cite{D63}. Since then, the property has been established for several important classes of Banach spaces. These include $C(K)$ whenever $K$ is perfect, $L_1(\mu)$ whenever $\mu$ is nonatomic , as well as Lipschitz-free spaces $\mathcal F(M)$ and Lipschitz spaces $\operatorname{Lip}(M)$ when $M$ is a length metric space. For further informations and recent developments on this topic, the readers are referred to  \cite{DMP,J23,  KSSW, KMZW,MO,MZ,  S00, W, W01, Z} and the references therein.
	
		An interesting connection between the strong Birkhoff-James orthogonality and the Daugavet property emerges in the extreme case $\varepsilon=1$. Indeed, for $T\in\mathcal{L}(X)$, we have
	\[
	I\perp_{SB}^{1}T	\iff	\|I+\lambda T\|=1+\|\lambda T\|,	\qquad \forall\lambda\in\mathbb K.
	\]
		Thus, $ I\perp_{SB}^{1}T $ precisely when every scalar multiple of $T$ satisfies the Daugavet equation. In particular, 
	\[
X\,  \text{has Daugavet property} \, \iff 	I\perp_{SB}^{1}T
	\, \, \text{for every rank-one }T\in \mathcal{L}(X).
	\]
 This observation provides a natural link between  Birkhoff-James orthogonality and the Daugavet property, and motivates our investigation of quantitative versions of this notion.

	\begin{definition}
		Let $X$ be a Banach space and let $\varepsilon \in [0,1].$ We say that
		$X$ has $\varepsilon$-Daugavet property if for every rank $1$ operator $T \in \mathcal{L}(X)$, 
		\[
		\|I+ T\| \geq 1+ \varepsilon \|T\|.
		\]
	\end{definition}
	
	The associated Daugavet number is defined as follows.
	
		\begin{definition}
		Let $X$ be a Banach space such that $\dim X \geq 2$. We define  the \emph{Daugavet number} of $X$ by 
		\[
		\mathcal{D}(X) = \sup \{ \varepsilon \in [0,1]: X  \, \text{has the} \, \, \varepsilon\text{-Daugavet property}\}.
		\]
	\end{definition}
		It follows directly from the definition that $\mathcal{D}(X)\leq 1 $, and the classical Daugavet property is recovered at the right endpoint:
	\[
	X\text{ has the Daugavet property}
	\iff
	\mathcal D(X)=1.
	\]
	
	 One of the main results  of this work is a complete characterization of the $\varepsilon$-Daugavet property, which reveals its equivalence with the $\varepsilon$-strong BJ orthogonality condition and a condition involving numerical range. More precisely, we have the following theorem.
	
	\begin{theorem}
		Let $X$ be a Banach space and let $\varepsilon_0 \in [0,1].$ Then the following are equivalent: 
		\begin{itemize}
			\item[(i)] $X$ has the $\varepsilon_0$-Daugavet property
			\item[(ii)] $ I \perp_{SB}^{\varepsilon_0} T,$ for every rank $1$ operator $T \in \mathcal{L}(X).$
			\item [(iii)] $ \varepsilon_0\mathbb{D}_{\mathbb{K}}\subset \overline{\operatorname{conv}} \,  W(T),$ for any rank $1$ operator $T \in S_{\mathcal{L}(X)}.$
			\item[(iv)] For any $x \in S_X, f \in S_{X^*}, \delta> 0,$ there exists $y \in S_{X}, y^* \in S_{X^*}$ such that 
			\[
			\Re \, y^*(y) > 1 -\delta \quad \text{and} \quad \Re \, y^*(x) f(y) > \varepsilon_0- \delta. 
			\]
		\end{itemize} 
	\end{theorem}
	The characterization is established in Theorem \ref{theorem:epsilon} and serves as a principal tool in the subsequent study of the Daugavet number. Among the main results of this work, we obtain precise estimates for the Daugavet number of $p$-sums of Banach spaces, as stated below.
	
	\begin{theorem}
		Let $X_1, X_2$ be Banach spaces. Then the following holds:
		\begin{itemize}
			\item [(i)] $\mathcal{D}(X_1 \oplus_1 X_2)= \min \{ \mathcal{D}(X_1), \mathcal{D}(X_2)\}$
			\item [(ii)] $\mathcal{D}(X_1 \oplus_\infty X_2)= \min \{ \mathcal{D}(X_1), \mathcal{D}(X_2)\}$
			\item[(iii)] For any $ 1 < p < \infty$ and $\frac{1}{p}+ \frac{1}{q}=1,$ 
			\[
			p^{-\frac{1}{p}} q^{-\frac{1}{q}}  (\min \{ \mathcal{D}(X_1), \mathcal{D}(X_2)\}  )^2\leq \mathcal{D}(X_1 \oplus_p X_2) \leq \min \{p^{-\frac{1}{p}} q^{-\frac{1}{q}}, \mathcal{D}(X_1), \mathcal{D}(X_2) \}.
			\]
		\end{itemize}
	\end{theorem}

	  The above result is established as Theorem \ref{p-sum} and Theorem \ref{infty}.
	  This enables us to construct explicit examples of Banach spaces whose Daugavet numbers lie strictly between $0$ and $1$. 
	  The finite-dimensional case presents a further aspect of the invariant. Unlike the classical Daugavet property, which cannot hold in finite dimensions, the Daugavet number is defined for every Banach space of dimension at least two. In real finite-dimensional settings, we provide a complete  characterization of the spaces with Daugavet number   $0$. In particular we obtain the following result.
	  
	  \begin{theorem}
	  		Let $X$ be a finite-dimensional real Banach space with $\dim X\geq2$. Then the following are equivalent:
	  		\begin{itemize}
	  			\item[(i)] $\mathcal D(X)=0$
	  			\item[(ii)] there exist a hyperspace $Y$ of $X$ and $x\in X\setminus\{0\}$ with $Y\perp_B x$
	  			\item[(iii)] there exists a hyperspace $Y$ of $X$ and a norm $1$ projection from $X$ onto $Y$.
	  		\end{itemize} 
	  \end{theorem}
 
 	Theorem \(\ref{D(X)=0}\) establishes this characterization. It also leads to a conclusion about the size of the set of norms for which the Daugavet number is positive, in the finite-dimensional context.

	\begin{theorem}
			Let $X$ be a finite-dimensional real Banach space with $\dim X\geq 3$, and let $N(X)$ be the set of all norms on $X$.
		The set of norms on $X$ for which $\mathcal{D}(X)>0$ contains an open and dense subset of the set $N(X)$. In other words, the set of all norms  where $\mathcal{D}(X)=0$ is a nowhere dense set in $N(X).$
	\end{theorem}
	The above result is established as Corollary \ref{dense}.
	This finite-dimensional behaviour distinguishes the Daugavet number from the
	related invariant introduced by Mart\'{\i}n \cite{M}, known as the
	\emph{Daugavet index}. For an infinite-dimensional Banach space $X$, the
	Daugavet index of $X$ is defined by
	\[
	\operatorname{daug}(X)=\sup\left\{m\in[0,1]: \|I+T\|\geq 1+m\|T\|
	\text{ for every } T\in\mathcal{K}(X)\right\}.
	\]
	Our approach through $\varepsilon$-strong Birkhoff-James orthogonality also
	provides a characterization of the Daugavet index. More precisely, we have the
	following theorem.
	
	\begin{theorem}
		Let $X$ be an infinite-dimensional Banach space and let
		$\varepsilon_0\in[0,1]$. Then the following are equivalent:
		\begin{itemize}
			\item[(i)] $\operatorname{daug}(X)\geq\varepsilon_0$.
			\item[(ii)] $I\perp_{SB}^{\varepsilon_0}T$ for every $T\in\mathcal{K}(X)$.
			\item[(iii)] $\varepsilon_0\mathbb{D}_{\mathbb{K}}\subset
			\overline{\operatorname{conv}}\,W(T)$ for every $T\in S_{\mathcal{K}(X)}$.
		\end{itemize}
	\end{theorem}
	This is established as part of Theorem \ref{theorem:index}. In particular,
	$\operatorname{daug}(X)$ is the largest $\varepsilon\in[0,1]$ such that
	$I\perp_{SB}^{\varepsilon}T$ for every compact operator $T$ on $X$. Thus, the
	Daugavet index and the Daugavet number admit parallel descriptions, the former
	involving all compact operators and the latter only rank one operators. 
Let us note that the  newly introduced Daugavet number is a
	meaningful invariant in \emph{every} Banach space of dimension at least two.  Indeed, Proposition \ref{0} establishes that $ 0\leq\mathcal{D}(X)\leq 1$, for any space $X$ with $\dim X \geq 2.$
 For every infinite-dimensional Banach space $X$, the definition yields
	\[
	\operatorname{daug}(X)\leq\mathcal{D}(X),
	\]
	and Corollary \ref{different} shows that this inequality can be strict. Hence
	the two invariants are genuinely different  in the infinite-dimensional
	setting.

Their distinction is  even more striking in finite dimensions: while  the
Daugavet index is conventionally taken to be zero and hence carries no information, the Daugavet number need not be zero. Indeed, Corollary
	\ref{dense} shows that, for a finite-dimensional real Banach space $X$ with
	$\dim X\geq 3$, the set of norms on $X$ for which $\mathcal{D}(X)=0$ is nowhere
	dense in the space of all norms on $X$. This motivates our introduction of the
	Daugavet number as a quantitative tool for investigating the extent to which a
	Banach space exhibits Daugavet-type behaviour.

	\section{ $\varepsilon$-Strong Birkhoff-James orthogonality}

 We begin by recalling a well-known characterization of the  right hand directional derivative of the norm.
 
	\begin{lemma}\label{lemma:derivative}
		Let $x\in X\setminus\{0\}$ and $y\in X$. Then
		\[
		\lim_{t\to 0^+}\frac{\|x+ty\|-\|x\|}{t}
		= \sup_{ f  \in J(x)}\Re  \, f(y).
		\]
	\end{lemma}
	
	We now establish a characterization of the $\varepsilon$-strong Birkhoff-James orthogonality in terms of support functionals.

	\begin{theorem}\label{functional}
		Let $X$ be a Banach space and $x, y \in X.$ Let $\varepsilon \in [0,1].$ Then the following are equivalent:
		\begin{itemize}
			\item[(i)] $ x \perp_{SB}^\varepsilon y$
		\item[(ii)]  $\displaystyle\sup_{f\in J(x)} \Re \, \bigl(\mu  f(y)\bigr) \geq \varepsilon\|y\|,$  for every $ \mu \in\mathbb{K},\ |\mu|=1$
		 \item[(iii)] $ \varepsilon\|y\|\mathbb D_{\mathbb{K}}\subseteq V(X,x,y),$ where $ \mathbb D_{\mathbb{K}}:=\{\lambda\in\mathbb{K}:|\lambda|\leq1\}.$
					\end{itemize}
	\end{theorem}

	 \begin{proof}
	 	\textbf{(i) $\implies$ (ii):} Fix $\mu \in\mathbb{K}$ with $|\mu |=1$. Since
	 	$x \perp_{SB}^\varepsilon \mu  y$, then for any $t>0$, we have
	 	\[
	 	\|x+t\mu y\|\geq\|x\|+t\varepsilon\|y\|,
	 	\]
	 	so
	 	\[
	 	\frac{\|x+t\mu y\|-\|x\|}{t}
	 	\geq \varepsilon\|y\| .
	 	\]
	 	Letting $t\to0^+$ and applying Lemma \ref{lemma:derivative}, we get
	 	\[
	 	\sup_{f\in J(x)}\Re \, \big(\mu f(y)\big)	= 	\lim_{t\to0^+}	\frac{\|x+t\mu y\|-\|x\|}{t}	\geq\varepsilon\|y\|.
	 	\]
	 	Since $\mu$ was arbitrary with $ |\mu |=1$, (ii) holds.
	 	
	 	 \textbf{(ii) $\implies$ (iii):} Suppose on the contrary assume that $ z_0 \in \mathbb{K}$ such that $|z_0| \leq  \varepsilon\|y\|$ and $z_0 \notin V(X, x, y).$ As $V(X, x,y)$ is convex, it is easy to observe that there exists $\mu \in \mathbb{K}$ with $|\mu|=1$ such that 
	 	\[ \Re \, (\mu  z_0 ) > \sup_{z \in V(X, x, y)}\Re \,( \mu  z) = \sup_{f \in J(x)} \Re \,  \big(\mu  f(y) \big). \]
	 On the other hand, since $|\mu|=1$, we have $
	 \Re(\mu z_0)\leq |z_0|  \leq\varepsilon\|y\|. $
	 Consequently, 
	 \[
	 \sup_{f\in J(x)}\Re\bigl(\mu f(y)\bigr)  <\varepsilon\|y\|, \]
	 which contradicts condition  (ii). Hence,  (iii) holds.
	 	
	 		\textbf{(iii) $\implies$ (i):}  Let $\lambda \in  \mathbb{K}$. If $\lambda=0$, the desired inequality is immediate. Otherwise, write $ \lambda=|\lambda|\mu,$ where $ |\mu|=1.$ Take   $	\alpha=\varepsilon\|y\|\overline{\mu} \in \mathbb{K}. $
	 		Since
	 		\[
	 		\varepsilon\|y\|\mathbb D_{\mathbb{K}}
	 		\subset V(X,x,y),
	 		\]
	 		there exists $f\in J(x)$ such that $	f(y)=\alpha.$
	 		Therefore, $ \mu f(y)	=	|\alpha|=	\varepsilon\|y\|,$ and consequently,  
	 			 \begin{equation*}
	 			\|x+\lambda y\|\geq \Re f(x+\lambda y)=   \|x\|+ \,\Re\big(\lambda f(y)\big)  = \|x\|+ |\lambda| \,\Re\big(\mu f(y)\big) 
	 			\geq  \|x\|+\varepsilon |\lambda| \|y\|. 
	 		\end{equation*}
	 		As $\lambda$ was arbitrary, we get $x\perp_{SB}^\varepsilon y$.
	 	 \end{proof}
	 	 
	 	 As an immediate consequence, at $\varepsilon=0,$ we obtain the James characterization \cite[Th. 2.1]{J} of Birkhoff-James orthogonality.
	 	 
	 	 \begin{cor}\label{J}
	 	 	Let $X$ be a Banach space and let $x,y \in X.$ Then $x \perp_B y$ if and only if there exists an $f \in J(x)$ such that $f(y)=0.$
	 	 \end{cor}

	The characterization established in Theorem \ref{functional} allows us to relate the existence of \(\varepsilon\)-strong Birkhoff-James orthogonality to the pointwise smoothness. We first consider the real case, where a complete characterization can be obtained.

\begin{prop}
	Let $X$ be a real Banach space. Then $x\in S_X$ is a non-smooth
	point if and only if there exist an $\varepsilon>0$ and a non-zero $y\in X$ such that
	$x\perp_{SB}^{\varepsilon}y$.
\end{prop}

\begin{proof}
Let $x$ be  non-smooth and let  $f,g\in J(x)$ be distinct.  Choose	$z\in X$ such that $f(z)\neq g(z)$ and, without loss of generality we assume that	$f(z)>g(z)$. Take $a \in \mathbb{R}$ with  $	g(z)<a<f(z)$	and let $y=z-ax$. Then
	\[
	f(y)=f(z)-a>0 	\qquad\text{and}\qquad	g(y)=g(z)-a<0.
	\]
	Since $J(x)$ is convex, $V(X,x,y)$ is also a convex subset of $\mathbb{R}$	containing both $f(y)$ and $g(y)$. Hence, for
	\[
	\varepsilon=\frac{\min\{f(y),-g(y)\}}{\|y\|}>0,
	\]
	we have
	\[
	[-\varepsilon\|y\|,\varepsilon\|y\|]\subset V(X,x,y).
	\]
Following Theorem \ref{functional},	we get that $x\perp_{SB}^{\varepsilon}y$.

Conversely, suppose on the contrary we assume that $x$ is smooth, then $J(x) $ is singleton and consequently, the set $V(X, x, y)$ is singleton for any $y \in X.$  Therefore, from Theorem \ref{functional}, we get that there exists no $\varepsilon > 0$ and no $y \in X$ such that $x \perp_{SB}^\varepsilon y.$ This completes the proof.
\end{proof}

\begin{remark}
	 The preceding proposition does not extend to complex
	Banach spaces in general.  Indeed, consider $X=\ell_\infty^2$ and 	$x=(1,1)\in S_X$. Then $x$ is non-smooth, while for every
	$y=(y_1,y_2)\in X$,
	\[
	V(X,x,y)	=	\{ty_1+(1-t)y_2:0\leq t\leq1\},
	\]
	which is a line segment in $\mathbb C$. Consequently, $V(X,x,y)$	cannot contain a disk $\varepsilon\|y\| \mathbb{D}$ for any	$\varepsilon>0$. This shows that non-smoothness alone does not guarantee the existence of such an orthogonality
	over the complex field.
\end{remark}

For complex Banach spaces, the following proposition provides a sufficient condition for the existence of $\varepsilon$-strong Birkhoff-James orthogonality.

\begin{prop}
	Let $X$ be a complex Banach space and let  $x\in S_X.$  If $\dim span J(x) > 2$ then there exist $\varepsilon>0$ and $y\in X$ such that	$x\perp_{SB}^{\varepsilon}y$.
\end{prop}

\begin{proof}
Let $\dim span J(x) > 2$ and 	let  $f,g, h \in J(x)$ be such that $\{f,g,h\}$ are linearly independent. Choose $z \in X$ such that $f(z),g(z)$ and $h(z)$
are not collinear in $\mathbb{C}$. Let $a \in \mathbb{C}$ such that $ a = \frac{1}{3} f(z) + \frac{1}{3} g(z)+ \frac{1}{3} h(z).$ Take $y = z- ax.$  Then observe that 
	\[
	0 = \frac{1}{3} f(y)+ \frac{1}{3} g(y)+ \frac{1}{3} h(y).
	\]
	Moreover, $f(y),g(y),h(y)$ are also not collinear. Hence $0$ belongs to the interior of the triangle $
	\operatorname{conv}\{f(y),g(y),h(y)\}\subseteq V(X,x,y).$
	Consequently, there exists $r>0$ such that
	\[
	r\mathbb{D} \subseteq V(X,x,y).
	\]
	Taking $\varepsilon=r/\|y\|$, we obtain
	\[
	\varepsilon\|y\|\mathbb D\subseteq V(X,x,y),
	\]
	and therefore $x\perp_{SB}^{\varepsilon}y$.
\end{proof}

As a consequence of James characterization ( Corollary \ref{J}) of the  Birkhoff-James orthogonality, it is immediate that any Banach space contains an orthogonality pair, i.e., $(x,y) \in X \times X $ such that $ x \perp_B y.$ However, as the preceding propositions demonstrate, the existence of an $\varepsilon$-strong Birkhoff-James orthogonal pair is not guaranteed in an arbitrary Banach space. On the other hand, whenever such a pair $(x, y)$ exists, the subspace spanned by $\{x,y\}$ is necessarily close to  $\ell_1^2$, in the sense of the Banach-Mazur distance, provided that $\varepsilon$ is close to $1$. In particular, when $\varepsilon=1$, this subspace is isometrically isomorphic to $\ell_1^2$.
To make this precise, we first recall the definition of the Banach-Mazur distance. For two isomorphic Banach spaces $X$ and $Y$, the Banach-Mazur distance between them is defined by
\[
d(X,Y)=\inf\{\|T\|\|T^{-1}\|: T:X\to Y \text{ is an isomorphism}\}.
\]

\begin{prop}
	Let $X$ be a Banach space and $x, y \in S_X.$ Suppose $M= span \{x,y\}$ and $\varepsilon \in (0,1].$  Then the following holds: 
	\begin{itemize}
		\item [(i)]  If $x \perp_{SB}^\varepsilon y $ then the Banach-Mazur distance $d(M, \ell_1^2) \leq \frac{1}{\varepsilon}$ 
		\item[(ii)] $x \perp_{SB}^1 y$ if and only if there exists a linear isometric isomorphism $ T: M \to \ell_1^2$ such that $Tx = (\mu, 0), Ty= (0, \sigma),$ for some $|\mu |=1, |\sigma|=1.$ 
	\end{itemize}
\end{prop}

\begin{proof}
	(i) Let $ x \perp_{SB}^\varepsilon y$ and $\|x\|=\|y\|=1.$ Since the orthogonality is homogeneous, for any $\alpha, \beta \in \mathbb{K},$ we have 
	\[
	\|\alpha x+ \beta y \| \geq |\alpha| + \varepsilon |\beta|.
	\]
	We define $T: \ell_1^2 \to M$ by
	$$ T(\alpha, \beta)= \alpha x+ \beta y, \quad  	\text{for any} \, (\alpha, \beta) \in \ell_1^2.$$
 Clearly, $\|T(\alpha,\beta) \|= \| \alpha x+ \beta y\| \leq |\alpha|+ |\beta|= \|(\alpha, \beta) \|_1.$ So, $\|T\| \leq 1.$ Moreover, observe that
	 $$\|T^{-1} (\alpha x+ \beta y)\| = \| (\alpha, \beta)\|_1= |\alpha|+ |\beta| \leq  \frac{1}{\varepsilon} (|\alpha |+ \varepsilon |\beta|) \leq  \frac{1}{\varepsilon} \| \alpha x+ \beta y\|.  $$
	So, $\||T^{-1} \| \leq \frac{1}{\varepsilon}.$ Therefore, the Banach-Mazur distance $d(M, \ell_1^2) \leq \|T\| \|T^{-1} \| \leq \frac{1}{\varepsilon}.$\\
	
	(ii) Let $x \perp_{SB}^1 y.$ From (i), we have  $d(M, \ell_1^2) =1$ which implies that $M$ is isometrically isomorphic to $\ell_1^2$ and the above $T$ is an isometric isomorphism. Note that $T(x)= (1,0) $ and $T(y)= (0,1).$  
	
	Conversely, let $T: M \to \ell_1^2$ be an isometric isomorphism $Tx = (\mu, 0), Ty= (0, \sigma),$ for some $|\mu |=1, |\sigma|=1.$ Then for any $\lambda \in \mathbb{K},$ $T(x+ \lambda y)=( \mu, \sigma \lambda)$ and therefore
	\[
\| x+ \lambda y\| = \|T( x+ \lambda y) = \|(\mu , \sigma   \lambda ) \|_1= 1+ |\lambda|= \|x\|+ |\lambda|\|y\|.
	\]
	So, $x \perp_{SB}^1 y.$
\end{proof}

\begin{remark}
	It is well known that $1\leq d(M,\ell_1^2)\leq \frac{3}{2}$	for every two-dimensional real Banach space $M$ and whenever $M$ is over complex field, $ 1 \leq d(M, \ell_1^2) \leq 2.$	Consequently, whenever $\varepsilon>\frac{2}{3}$, the above	proposition yields a non-trivial bound $	d(M,\ell_1^2)<\frac{3}{2}.$
	Moreover, the estimate shows that the $ d(M,\ell_1^2) \to 1$ as
	$\varepsilon \to 1$.
\end{remark}

\noindent \textbf{A. Symmetricity of $\varepsilon$-strong BJ orthogonality:}

It is well known that Birkhoff-James orthogonality is not symmetric in general. The same is true of its $\varepsilon$-strong version. More precisely, the implication
\[
x\perp_{SB}^{\varepsilon}y \quad\Longrightarrow\quad y\perp_{SB}^{\varepsilon}x
\]
does not hold in general, even for a fixed $\varepsilon \in [0,1]$. We illustrate this with the following example.

\begin{example}
	Let $X = \ell_\infty^2(\mathbb{R})$ and $x=(1,1), y =(1, -\frac{1}{2}).$ Let $f_1, f_2 \in X^*,$ such that $f_1(x_1,x_2)= x_1$ and $f_2(x_1, x_2)= x_2,$ for any $(x_1, x_2) \in X.$
	Then  it is easy to observe that \[J(x)=\{ (1-t) f_1+ t f_2 : 0 \leq t \leq 1\}.\]
	Clearly, \begin{eqnarray*}
		V(X, x, y)= \{[(1-t) f_1+ t f_2]y:  0 \leq t \leq 1\}= \{ (1-t)- t \frac{1}{2}:  0 \leq t \leq 1\}= [-\frac{1}{2}, 1].
	\end{eqnarray*}
	Following Theorem \ref{functional}, we get $x \perp_{SB}^\frac{1}{2} y.$ However, it is easy to see that $y \not \perp_B x,$ so, $ y \not\perp_{SB}^\varepsilon x,$ for any $\varepsilon \in [0,1].$
\end{example} 

Interestingly, the situation is different in the extremal case $\varepsilon=1$, as shown by the following proposition.

\begin{prop}
	Let $X$ be a Banach space. The $1$-strong BJ orthogonality is symmetric,i.e., for any $x, y \in X,$ $$x \perp_{SB}^1 y \iff y \perp_{SB}^1 x.$$
\end{prop}

\begin{proof}
	Let $x \perp_{SB}^1 y$.  Let $\lambda \in \mathbb{K}\setminus \{0\},$ 
	$$	 \|y+ \lambda x \| = |\lambda | \bigg\| x+ \frac{1}{\lambda} y\bigg\| \geq |\lambda| \|x\|+ |\lambda |  \bigg\|\frac{1}{\lambda} y\bigg\| = \|y\|+ |\lambda|\|x\| .$$
	On the other hand, the triangle inequality gives $  \|y+ \lambda x \|  \leq \|y\|+ |\lambda|\|x\|.$
Therefore, for any $\lambda \in \mathbb{K},$  $  \|y+ \lambda x \| = \|y\|+ |\lambda|\|x\| .$ In other words, $ y \perp_{SB}^1 x.$ We can show the converse holds true in a similar way. 
\end{proof}

\noindent \textbf{B. Strong BJ orthogonality in function spaces and sequence spaces:}

We next obtain explicit characterization of $\varepsilon$-strong Birkhoff-James orthogonality in the space of vector valued bounded (continuous) functions.
	For  a non-empty set $K$ and a Banach space $X,$ the Banach space of all bounded functions defined from $K$ to $X,$  endowed with the supremum norm, is denoted by $\ell_{\infty}(K, X).$ Given a compact Hausdorff topological space $K$ and a Banach space $X$, we write $C(K, X )$ to denote the Banach space of all bounded continuous functions from $K$ to $X$, endowed with the supremum norm.
	
	\begin{prop}\label{theorem:martin}
	Let $K$ be a non-empty set and let $X$ be a Banach space. Let $C \subset S_{X^*}$ be such that $B_{X^*}= \overline{\operatorname{conv}}^{w^*} C .$ Then for $f, g \in S_{\ell_{\infty}(K, X )},$  the following are equivalent 
	\begin{itemize}
		\item [(i)] $ f \perp_{SB}^\varepsilon g$
		\item[(ii) ]	$\varepsilon  \mathbb{D}_{\mathbb{K}} \subset \operatorname{conv}\{ \lim y_n^*(g(k_n)): k_n \in K, y_n^* \in C, \forall n \in \mathbb{N}, \lim y_n^*(f(k_n))= 1\}.$
	\end{itemize} 
\end{prop}

\begin{proof}
	We consider the set $\mathcal{C} = \{y^* \otimes \delta_k: k \in K, y^* \in C \},$ where $[y^* \otimes \delta_k] (h)=y^*(h(k)), $ for any $h \in \ell_{\infty}(K, X).$ It is clear that   $\overline{\operatorname{conv}}^{w^*}\mathcal{C}= B_{\ell_{\infty}(K, X)^*}.$ From \cite[Th. 2.3]{MMQRS}, we observe that 
	\begin{eqnarray*}
		V(\ell_{\infty}(K, X), f, g) &= &\operatorname{conv} \{ \lim \phi_n(g): \phi_n \in \mathcal{C}, \lim \phi_n(f) = 1 \}\\
		&= & \operatorname{conv} \{ \lim y_n^*(g(k_n)): k_n \in K, y_n^* \in C, \lim y_n^*(f(k_n))= 1 \}.
	\end{eqnarray*}
		Following Theorem \ref{functional}, it completes the proof. 
\end{proof}

\begin{prop}\label{martin:continuous}
	Let $K$ be a compact Hausdorff space and let $X$ be a Banach space. Then  for $f, g \in S_{C(K, X )},$   the following are equivalent 
	\begin{itemize}
		\item [(i)] $ f \perp_{SB}^\varepsilon g$
		\item[(ii) ]	$\varepsilon \, \mathbb{D}_{\mathbb{K}} \subset \operatorname{conv}\{ y^*(g(k)): k \in K, y^* \in \operatorname{Ext} B_{X^*},   y^*(f(k))= 1 \}.$
	\end{itemize}
\end{prop}

\begin{proof}
Following \cite[Prop. 2.2]{MMQRS}, $$V(C(K, X), f, g)= \operatorname{conv} \{  \phi (g): \phi \in \operatorname{Ext} B_{C(K, X)^*}, \phi(f)= 1\}.$$ 
 It is well-known that $\operatorname{Ext} B_{C(K,X)^*} = \{ y^* \otimes \delta_k: k \in K, y^* \in \operatorname{Ext} B_{X^*}\},$ where $[y^* \otimes \delta_k](h)= y^*(h(k)),$ for any $h \in C(K, X).$ Therefore, we have 
 \[
V(C(K, X), f, g)=  \operatorname{conv}\{ y^*(g(k)): k \in K, y^* \in \operatorname{Ext} B_{X^*},   y^*(f(k))= 1 \}. 
 \]
 	Following Theorem \ref{functional}, it completes the proof. 
\end{proof}

For the scalar-valued case, we use the standard notation $C(K)$ for $C(K,\mathbb{K} )$. The preceding proposition then yields the following corollary.

\begin{cor}
		Let $K$ be a compact Hausdorff space.  Then  for $f, g \in S_{C(K)},$ 	the following are equivalent 
	\begin{itemize}
		\item [(i)] $ f \perp_{SB}^\varepsilon g$
		\item[(ii) ]	$\varepsilon \, \mathbb{D}_{\mathbb{K}} \subset \operatorname{conv}\big\{ \overline{f(k)}g(k): k \in K,    |f(k)|= 1 \big\}.$
			\end{itemize}
\end{cor}

\begin{proof}
Since here $X= \mathbb{K},$ the set $\operatorname{Ext} B_{X^*}= \mathbb{T}.$ Now for any $\theta \in \mathbb{T},$ $\theta f(k)= \|f\|=1 \implies |f(k)|=1$ and therefore $\theta= \overline{f(k)}.$ Therefore, applying above proposition we obtain the result.
\end{proof}

In the same spirit as the above corollary, we obtain the following characterisations for $\ell_\infty^n$ and $\ell_\infty.$

\begin{cor}
Let $X=\ell_{\infty}^n$ and $x=(x_1, x_2, \ldots, x_n) \in S_X$. Then for any $y \in X,$  
	the following are equivalent 
	\begin{itemize}
		\item [(i)] $ x \perp_{SB}^\varepsilon y$
		\item[(ii) ]	$\varepsilon \, \mathbb{D}_{\mathbb{K}} \subset \operatorname{conv}\{ \overline{x_k}y_k : 1 \leq k \leq n,    |x_k|=1 \}.$
	\end{itemize}
\end{cor}

\begin{cor}
	Let $X=\ell_{\infty}$ and $x=(x_1, x_2, \ldots) \in S_X$. Then for any $y \in X,$  
	the following are equivalent 
	\begin{itemize}
		\item [(i)] $ x \perp_{SB}^\varepsilon y$
		\item[(ii) ]	$\varepsilon \, \mathbb{D}_{\mathbb{K}} \subset \operatorname{conv}\{ \lim_{k \to \infty} \overline{x_{n_k}}y_{n_k}: n_k \in \mathbb{N}, \lim_{k \to \infty}  |x_{n_k}|=1\}.$
	\end{itemize}
\end{cor}

	\noindent \textbf{ C. Strong BJ orthogonality in the space of all operators:}

We now consider $\varepsilon$-strong Birkhoff-James orthogonality in spaces of bounded and compact operators.  For  $T \in \mathcal{L}(X, Y),$ the norm attainment set of $T,$  denoted by $M_T,$ is defined as $M_T=\{x \in S_X: \|Tx\|=\|T\|\}.$ 	

\begin{prop}\label{prop:SBJ-operators}
	Let $X, Y$ be Banach spaces and  $\varepsilon \in [0,1]$. Let $C \subset S_X$ and $ D \subset S_{Y^*}$ be such that
	$B_X= \overline{\operatorname{conv}}(C)$  and $B_{Y^*}= \overline{\operatorname{conv}}^{w^*}(D).$ 
   Then, for
	$T, A \in S_{\mathcal{L}(X,Y)}$, the following are equivalent:
	\begin{itemize}
		\item[(i)] $T \perp_{SB}^{\varepsilon} A$;
		\item[(ii)] $\varepsilon \,  \mathbb{D}_{\mathbb{K}} \subset
		\operatorname{conv}\bigl\{ \lim y_n^*(Ax_n) : x_n \in C,\ y_n^* \in D\
		\forall n \in \mathbb{N},\ \lim y_n^*(Tx_n) = 1\bigr\}.$
	\end{itemize}
\end{prop}

\begin{proof}
	The result follows as a corollary of Proposition \ref{theorem:martin}, as $\mathcal{L}(X, Y)$ is a closed subspace of $\ell_{\infty}(C, Y).$ 
\end{proof}

For compact operators, a more explicit characterisation can be obtained by exploiting the description of the extreme points of the dual unit ball of $(\mathcal{K}(X,Y))^*$.
 For $x^{**} \in X^{**}$ and $y^* \in Y^*$,  we define the functional $x^{**}\otimes y^* \in \mathcal{K}(X,Y)^*$ by
$$[x^{**} \otimes y^*](T) := x^{**}(T^* y^*) \qquad \forall T \in \mathcal{K}(X,Y).$$

\begin{prop}\label{prop:SBJ-compact}
	Let $X, Y$ be Banach spaces and let $\varepsilon \in [0,1]$. Then, for
	$T, A \in S_{\mathcal{K}(X,Y)}$, the following are equivalent:
	\begin{itemize}
		\item[(i)] $T \perp_{SB}^{\varepsilon} A$;
		\item[(ii)] $\varepsilon \, \mathbb{D}_{\mathbb{K}} \subset
		\operatorname{conv}\bigl\{ x^{**}(A^* y^*) : x^{**} \in \operatorname{Ext} B_{X^{**}},
		y^* \in \operatorname{Ext} B_{Y^*}, x^{**}(T^* y^*) = 1\bigr\}.$
	\end{itemize}
\end{prop}

\begin{proof}
	Following \cite[Prop. 2.2]{MMQRS}, 
	\[
		V(\mathcal{K}(X,Y), T, A)	= \operatorname{conv}\{ \phi(A) : \phi \in \operatorname{Ext} B_{\mathcal{K}(X,Y)^*},\
	\phi(T) = \|T\|=1 \}.
	\]
	It is well known from  \cite[Th. 1.3]{RS} that
	\[
	\operatorname{Ext} B_{\mathcal{K}(X,Y)^*}	= \{ x^{**} \otimes y^* : x^{**} \in \operatorname{Ext} B_{X^{**}},\ 	y^* \in \operatorname{Ext} B_{Y^*} \}.
	\]
Therefore
	\[
	V(\mathcal{K}(X,Y), T, A)
	= \operatorname{conv}\{ x^{**}(A^* y^*) : x^{**} \in \operatorname{Ext} B_{X^{**}},\
	y^* \in \operatorname{Ext} B_{Y^*},\ x^{**}(T^* y^*) = 1\}.
	\]
	Following Theorem~\ref{functional}, it completes the proof.
\end{proof}

We record two consequences of the preceding propositions. 

\begin{cor}\label{cor:SBJ-reflexive}
	Let $X$ be a reflexive Banach space, let $Y$ be a Banach space, and let
	$\varepsilon \in [0,1]$. Then, for $T, A \in S_{\mathcal{K}(X,Y)}$, the following are
	equivalent:
	\begin{itemize}
		\item[(i)] $T \perp_{SB}^{\varepsilon} A$;
		\item[(ii)] $\varepsilon  \, \mathbb{D}_{\mathbb{K}} \subset
		\operatorname{conv}\big\{ y^*(Ax) : x \in \operatorname{Ext} B_X,\
		y^* \in \operatorname{Ext} B_{Y^*},\ y^*(Tx) = 1 \big\}.$
	\end{itemize}
\end{cor}

\begin{cor}\label{cor:SBJ-finite}
	Let $X$ be a finite-dimensional Banach space, let $Y$ be a Banach space, and
	let $\varepsilon \in [0,1]$. Then, for $T, A \in S_{\mathcal{L}(X,Y)}$, the following
	are equivalent:
	\begin{itemize}
		\item[(i)] $T \perp_{SB}^{\varepsilon} A$;
		\item[(ii)] $\varepsilon  \, \mathbb{D}_{\mathbb{K}} \subset
		\operatorname{conv}\big\{ y^*(Ax) : x \in \operatorname{Ext} B_X,\
		y^* \in \operatorname{Ext} B_{Y^*},\ y^*(Tx) = 1\big\}.$
	\end{itemize}
\end{cor}

Applying Proposition \ref{prop:SBJ-operators} to the space of bounded operators on a Hilbert space, we obtain the following characterisation.

\begin{prop}
		Let $\mathcal{H}$ be a Hilbert space and $T, A \in S_{\mathcal{L}(\mathcal{H})}.$ Let $\varepsilon \in [0,1].$  Then the following are equivalent:
		\begin{itemize}
			\item [(i)] $T \perp_{SB}^\varepsilon A$
			\item [(ii)] $\varepsilon \, \mathbb{D} \subset \operatorname{conv} \{ \lim \langle Ax_n, Tx_n \rangle: x_n \in S_{\mathcal{H}}, \lim \|T x_n\|= 1\}$
				\end{itemize}
\end{prop}

\begin{proof}
	Following Proposition \ref{prop:SBJ-operators} that $T \perp_{SB}^\varepsilon A$ if and only if 
	\[
	\varepsilon \, \mathbb{D} \subset \operatorname{conv} \{ \lim \langle Ax_n, y_n \rangle: x_n, y_n \in S_{\mathcal{H}},  \lim \langle Tx_n, y_n \rangle= 1\}.
	\]
	Observe that $  \lim \langle Tx_n, y_n \rangle= 1$ implies $ \lim  \|Tx_n\| =1$ and $ \lim \| Tx_n - y_n\|=0.$ So, 
	\[
	| \langle Ax_n, Tx_n \rangle - \langle Ax_n, y_n \rangle | \leq \| Ax_n\| \| Tx_n - y_n\| \to 0.
	\]
	Therefore, $\lim \langle Ax_n, y_n \rangle = \lim \langle Ax_n, Tx_n \rangle,$ and consequently, 
	\[
	\{ \lim \langle Ax_n, y_n \rangle: x_n, y_n \in S_{\mathcal{H}},   \langle Tx_n, y_n \rangle \to 1\}= \{ \lim \langle Ax_n, Tx_n \rangle: x_n \in S_{\mathcal{H}},   \|Tx_n\| \to 1\}.
	\]
	Hence the proof.
\end{proof}

For the case of compact operators, the above result is reformulated as the following.

\begin{cor}
	Let $\mathcal{H}$ be a Hilbert space and $T, A \in S_{\mathcal{K}(\mathcal{H})}.$ Let $\varepsilon \in [0,1].$  Then the following are equivalent:
	\begin{itemize}
		\item [(i)] $T \perp_{SB}^\varepsilon A$
		\item [(ii)] $\varepsilon \, \mathbb{D} \subset \operatorname{conv} \{ \langle Ax, Tx \rangle: x \in S_{\mathcal{H}}, \|T x\|= 1 \}$
	\end{itemize}
\end{cor}

	\vspace{0.6cm}
	\section{Quantitative version of  Daugavet Property}
	
	In this section we study the newly introduced quantitative  version of the Daugavet property. We start with the characterization of this property applying the characterization obtained for the stronger version of Birkhoff-James orthogonality, which is discussed in the previous section in detail.
	
    \begin{theorem}\label{theorem:epsilon}
	Let $X$ be a Banach space and let $\varepsilon_0 \in [0,1].$ Then the following are equivalent: 
	\begin{itemize}
		\item[(i)] $X$ has the $\varepsilon_0$-Daugavet property
		\item[(ii)] $ I \perp_{SB}^{\varepsilon_0} T,$ for every rank $1$ operator $T \in \mathcal{L}(X).$
		\item[(iii)] $ \varepsilon_0\mathbb{D}_{\mathbb{K}}\subset \overline{\operatorname{conv}} \,  W(T),$ for any rank $1$ operator $T \in S_{\mathcal{L}(X)}.$
		\item[(iv)] For any rank $1$ operator $T \in S_{\mathcal{L}(X)},$
		\[
		\varepsilon_0 \mathbb{D}_{\mathbb{K}} \subset \operatorname{conv}\{ \lim x_n^*(Tx_n): x_n \in S_X, x_n^* \in S_{X^*}, x_n^*(x_n) \to 1\}.
		\]
		\item[(v)] For any $x \in S_X, f \in S_{X^*},$
		\[
		\varepsilon_0 \mathbb{D}_{\mathbb{K}} \subset \operatorname{conv}\{ \lim x_n^*(x) f(x_n): x_n \in S_X, x_n^* \in S_{X^*}, x_n^*(x_n) \to 1\}.
		\]
		\item[(vi)] For any $x \in S_X, f \in S_{X^*}, \delta> 0,$ there exists $y \in S_{X}, y^* \in S_{X^*}$ such that 
		\[
		\Re \, y^*(y) > 1 -\delta \quad \text{and} \quad \Re \, y^*(x) f(y) > \varepsilon_0- \delta. 
		\]
	%	\item[(vi)] For any $x \in S_X, f \in S_{X^*}, \delta> 0,$ there exists $y \in S_{X}$ such that 	\[	\Re \, f(y) > \varepsilon_0 -\delta \quad \text{and} \quad \|x+y\| > 1+\varepsilon_0- \delta. 	\]
	\end{itemize} 
\end{theorem}

\begin{proof}
	(i) $\iff $ (ii):  Let $T \in \mathcal{L}(X)$ be a rank $1$ operator and $\lambda \in \mathbb{K}.$ Since $\lambda T$ also is  a rank $1$ operator and $X$ has the $\varepsilon_0$-Daugavet property, we have  
	\[
	\| I + \lambda T \|  \geq 1+ \varepsilon_0 |\lambda| \|T\|.
	\]
	This implies $ I \perp_{SB}^{\varepsilon_0} T.$ As $T$ is arbitrary rank $1$ operator, we obtain (ii). Converse direction follows directly from the definitions.

(ii) $\iff $ (iii):  For any rank $1$ operator $T \in S_{\mathcal{L}(X)}$, following Theorem \ref{functional}, we have  $I \perp_{SB}^{\varepsilon_0} T$ if and only if $ \varepsilon_0  \mathbb{D}_{\mathbb{K}} \subset V(\mathcal{L}(X), I, T).$ Since $\varepsilon_0$-strong Birkhoff-James orthogonality is homogeneous, and $ V(\mathcal{L}(X), I, T)= \overline{\operatorname{conv}} W(T),$ we get (ii) and (iii) are equivalent.
	
(ii) $\iff$(iv):   Applying Proposition \ref{prop:SBJ-operators} directly, we get (ii) and (iv) are equivalent.
	
(iv) $\iff$(v):   A rank $1$ operator  $T \in S_{\mathcal{L}(X)}$ can be written as  $Tz=f(z)x$, with $f\in S_{X^*}$, $x\in S_X$.
For such $T$, $x_n^*(Tx_n)=x_n^*(x)f(x_n)$, this shows the equivalence of (iv) and (v).
	
(v)$\implies$(vi): Fix $x \in S_X, f \in S_{X^*}$ and $\delta> 0.$ Let 
\[
\Omega = \operatorname{conv}\{ \lim x_n^*(x) f(x_n): x_n \in S_X, x_n^* \in S_{X^*}, x_n^*(x_n) \to 1\}.
\]
As $\varepsilon_0 \in \Omega,$ it is easy to observe that   there exist sequences $\{x_n\}\subset S_X$ and
	$\{x_n^*\}\subset S_{X^*}$ such that
	\[
	x_n^*(x_n)\to 1 \quad\text{and}\quad 	\Re \left(\lim_{n\to\infty} x_n^*(x)f(x_n)\right) > \varepsilon_0 - \frac{\delta}{2}.
	\]
	Consequently, for a sufficiently large $n$,
	\[
\Re \, x_n^*(x_n)>1-\delta	\quad\text{and}\quad	\Re \, \bigl(x_n^*(x)f(x_n)\bigr) > \varepsilon_0 - \delta.
	\]
	Taking $y=x_n$ and $y^*=x_n^*$ for such an $n$, we obtain (vi).
	
 (vi) $\implies $ (v): Fix $x\in S_X$ and $f\in S_{X^*}$. Let $\mu\in\mathbb K$ with $|\mu|=1$. Since $\mu f \in S_{X^*}$, we apply the  condition (vi) and get that for every
$n \in \mathbb{N}$, there exist $y_n \in S_X$ and $y_n^*\in S_{X^*}$ such that
\[
\Re \, y_n^*(y_n)>1-\frac{1}{n} \quad\text{and}\quad \Re \, \bigl(\mu y_n^*(x)f(y_n)\bigr)
>\varepsilon_0 -\frac{1}{n}.
\]
As $|y_n^*(y_n)|\le1$, we have $$|1-y_n^*(y_n)|^2 \leq 2\bigl(1- \Re \, y_n^*(y_n)\bigr)<2/n,$$ and so $y_n^*(y_n)\to1$.
Moreover, the sequence $\{y_n^*(x)f(y_n)\}$ is bounded. Passing to a subsequence if necessary, we may assume that $ y_n^*(x)f(y_n)\to \gamma $ for some $\gamma \in\mathbb{K}$. By the definition of $\Omega$, we have $\gamma \in\Omega$. Also we obtain  $\Re \, \mu \gamma  \geq\varepsilon_0.$ Since $\mu$ was arbitrary, it follows that
\[
\sup_{\gamma \in\Omega}\Re\,\mu \gamma \geq\varepsilon_0 \qquad \text{for every }\mu\in\mathbb K,\ |\mu|=1.
\]
This is equivalent to $ \varepsilon_0 \, \mathbb D_{\mathbb K}\subseteq\Omega.$
Hence (v) holds.
\end{proof}

The following is the characterization of the Daugavet property, as a direct consequence of the above theorem by considering $\varepsilon_0=1.$

	\begin{cor}\label{W(T)}
	Let $X$ be a Banach space. Then the following are equivalent:
	\begin{itemize}
		\item[(i)] $X$ has the Daugavet Property
		\item[(ii)] $I \perp_{SB}^1 T,$ for any rank $1$ operator $T \in \mathcal{L}(X)$
		\item[(iii)] $V(\mathcal{L}(X), I, T) =  \|T\|\mathbb{D}_{\mathbb{K}},$ for any rank $1$ operator $T \in \mathcal{L}(X)$.
		\item[(iv)] $\overline{\operatorname{conv}} \, W(T) = \|T\|\mathbb{D}_{\mathbb{K}},$ for any rank $1$ operator $T \in \mathcal{L}(X)$.
			\item[(v)] For any $x \in S_X, f \in S_{X^*}, \delta> 0,$ there exists $y \in S_{X}, y^* \in S_{X^*}$ such that 
		\[
		\Re \, y^*(y) > 1 -\delta \quad \text{and} \quad \Re \, y^*(x) f(y) > 1- \delta. 
		\]
	\end{itemize}
\end{cor}

The  above arguments also yield a characterization of the Daugavet index introduced by Mart\'{i}n \cite{M}.

\begin{theorem}\label{theorem:index}
	Let $X$ be an infinite-dimensional Banach space and let $\varepsilon_0\in[0,1]$.
	Then the following are equivalent:
	\begin{itemize}
		\item[(i)] $\operatorname{daug}(X) \geq  \varepsilon_0$.
		\item[(ii)] $I\perp_{SB}^{\varepsilon_0}T$ for every $T\in\mathcal{K}(X)$.
		\item[(iii)] $\varepsilon_0\mathbb{D}_{\mathbb{K}}\subset
		\overline{\operatorname{conv}}\,W(T)$ for every $T\in S_{\mathcal{K}(X)}$.
		\item[(iv)] For every $T\in S_{\mathcal{K}(X)}$,
		\[
		\varepsilon_0\mathbb{D}_{\mathbb{K}}\subset\operatorname{conv}
		\{\lim x_n^*(Tx_n): x_n\in S_X,\ x_n^*\in S_{X^*},\ x_n^*(x_n)\to1\}.
		\]
		\item[(v)] For every $T\in S_{\mathcal{K}(X)}$ and $\delta>0$, there exist
		$y\in S_X$ and $y^*\in S_{X^*}$ such that
		\[
		\Re\,y^*(y)>1-\delta \quad\text{and}\quad \Re\,y^*(Ty)>\varepsilon_0-\delta.
		\]
	\end{itemize}
\end{theorem}

\begin{proof}
	(i) $\iff$ (ii): By the definition of $\operatorname{daug}(X)$, (i) holds if and only if $\|I+S\|\geq 1+\varepsilon_0\|S\|$ for every
	$S\in\mathcal{K}(X)$. Since $\lambda T\in\mathcal{K}(X)$ for all
	$\lambda\in\mathbb{K}$ and $T\in\mathcal{K}(X)$, this is equivalent to (ii).
	
	The equivalences (ii) $\iff$ (iii) $\iff$ (iv) and (iv) $\iff$ (v) follow as in
	the proof of Theorem \ref{theorem:epsilon}, replacing rank one operators by
	compact operators.
\end{proof}

\begin{cor}\label{cor:index}
	Let $X$ be an infinite-dimensional Banach space and let $\varepsilon_0\in[0,1]$.
	Then $\operatorname{daug}(X)=\varepsilon_0$ if and only if the following two
	conditions hold:
	\begin{itemize}
		\item[(i)] $I\perp_{SB}^{\varepsilon_0}T$ for every $T\in\mathcal{K}(X)$.
		\item[(ii)] For every $\varepsilon\in(\varepsilon_0,1]$, there exists
		$T_\varepsilon\in\mathcal{K}(X)$ such that
		$I\not\perp_{SB}^{\varepsilon}T_\varepsilon$.
	\end{itemize}
\end{cor}

We now return to the Daugavet number, which is the main object of our study.
We begin by establishing that the notion $\mathcal{D}(X)$ is meaningful for any space $X$ with $\dim X \geq 2.$

	\begin{prop}\label{0}
	For any Banach space $X$,  $0 \leq \mathcal{D}(X) \leq 1.$
\end{prop}

\begin{proof}
Let $T \in \mathcal{L}(X)$ be any rank $1$ operator and let $x \in \ker T \cap S_{X}.$ Then 
\[
\|I + T\| \geq \|(I+ T)x\| =\|x\|=1.
\]
This implies $X$ has the $0$-Daugavet property and therefore, $\mathcal{D}(X) \geq 0.$ From the triangular inequality, it is obvious that $\mathcal{D}(X) \leq 1.$
\end{proof}

\begin{prop}
	Let $\mathcal{H}$ be a Hilbert space. Then $\mathcal{D}(\mathcal{H})=0.$
\end{prop}

\begin{proof}
	Let $h \in S_{\mathcal{H}}$ and define $T : \mathcal{H} \to \mathcal{H}$ by $ Tx= \langle  x, h \rangle h,$ for any $x \in \mathcal{H}.$ Clearly, $T$ is rank $1$ and $\|T\|=1.$ Observe that
	\begin{eqnarray*}
		W(T)= \{ \langle Tx, x \rangle: x \in S_{\mathcal{H}}\} &=& \{ \langle x, h \rangle \langle h, x \rangle: \|x\|=1\}\\
		&=&  \{ |\langle x, h \rangle|^2 : \|x\|=1\}.
	\end{eqnarray*}
	Therefore, $ W(T) \subset [0,\infty).$ Following Theorem \ref{theorem:epsilon}, for any $\varepsilon> 0,$ $\mathcal{H}$ does not have $\varepsilon$-Daugavet property. Thus $\mathcal{D}(\mathcal{H})=0.$
	\end{proof}
	
	\begin{prop}\label{prop:dual}
		For any Banach space $X$, $\mathcal{D}(X^*) \leq \mathcal{D}(X).$
	\end{prop}
	
	\begin{proof}
	Let $\mathcal{D}(X^*) =\varepsilon.$	Suppose on the contrary that $X$ does not have the  $\varepsilon$-Daugavet property. This implies there exists a rank $1$ operator $T \in \mathcal{L}(X)$ such that $I \not\perp_{SB}^\varepsilon T.$ In other words, there exists $\lambda_0 \in \mathbb{K}$ such that 
		\[
		\|I + \lambda_0 T \| < 1 + \varepsilon |\lambda_0| \|T\|.
		\]
		Now observe that 
		\begin{eqnarray*}
		\|I +\overline{\lambda_0} T^*\| = \| I+ \lambda_0 T\|  <1 +  \varepsilon |\lambda_0| \|T\| = 1+ \varepsilon |\overline{\lambda_0} \|T^*\|.
		\end{eqnarray*}
		This implies $I \not\perp_{SB}^\varepsilon T^*$ in $\mathcal{L}(X^*).$ This contradicts that $X^*$ has the $\varepsilon$-Daugavet property.  
	\end{proof}

	From the above proposition, we get that $\mathcal{D}(X^{**}) \leq \mathcal{D}(X^*) \leq \mathcal{D}(X).$ Whenever, $X$ is reflexive, we obtain $\mathcal{D}(X)= \mathcal{D}(X^*).$

We now study the stability of this property under the $p$-sum, more importantly, by this we obtain explicit examples where $ 0 < \mathcal{D}(X)< 1.$ Before that we obtain the following observation.

\begin{prop}\label{prop:p-sum}
		Let $X_1, X_2 $ be Banach spaces. Then $\mathcal{D}(X_1 \oplus_p X_2) \leq \min \{\mathcal{D}(X_1), \mathcal{D}(X_2)\},$ \,  for any $ 1 \leq p \leq \infty.$
\end{prop}

\begin{proof}
 	Let $\mathcal{D}(X_1) = \varepsilon_0 \geq 0.$ This means $X_1$ has the $\varepsilon_0$-Daugavet property and  for any $\varepsilon > \varepsilon_0,$ there exists rank $1$ operator $T_\varepsilon \in \mathcal{L}(X_1)$ such that 
 \[
1 \leq 1+ \varepsilon_0 \|T_\varepsilon \| \leq  \|I+ T_\varepsilon\| < 1+ \varepsilon \|T_\varepsilon \|. 
 \]
 For every $T \in \mathcal{L}(X_1),$ we define $\widetilde{T}: X_1 \oplus_p X_2  \to X_1 \oplus_p X_2$ as $ \widetilde{T}( x, y)=  (Tx, 0),$ for any $(x,y) \in X_1 \oplus_p X_2.$ Whenever $T$ is rank $1$, $\widetilde{T}$ is also rank $1$. Moreover, it is easy to observe that for any $T \in \mathcal{L}(X_1), $ $\|\widetilde{T}\| =  \|T\|.$ Therefore,
 \begin{eqnarray*}
 \|\widetilde{I} + \widetilde{T_\varepsilon} \|^p = \sup_{(x,y) \in B_{X_1 \oplus_p X_2}} 	\| (\widetilde{I}+ \widetilde{T_\varepsilon}) (x, y) \|^p	&=& \sup_{(x,y) \in B_{X_1 \oplus_p X_2}}   \| (x+ T_\varepsilon x, y)\|^p\\
 	&=&  \sup_{(x,y) \in B_{X_1 \oplus_p X_2}} [ \| (I+ T_\varepsilon )x\|^p+  \|y\|^p ]\\
 	& \leq &   \sup_{(x,y) \in B_{X_1 \oplus_p X_2}}  [ \|I + T_\varepsilon \| ^p\|x\|^p + \|y\|^p]\\
 	&\leq&    \sup_{(x,y) \in B_{X_1 \oplus_p X_2}}  [\|I + T_\varepsilon \|^p  ( \|x\|^p+ \|y\|^p)]\\
 	&=&  \| I+ T_\varepsilon \|^p.
 	 \end{eqnarray*}
 Therefore, 
 \[
 \|\widetilde{I} + \widetilde{T_\varepsilon} \| \leq \|I+ T_\varepsilon \| < 1+ \varepsilon \|T_\varepsilon\|= 1+ \varepsilon \|\widetilde{T_\varepsilon}\|.
 \]
Therefore, $X_1 \oplus_p X_2$ does not have the $\varepsilon$-Daugavet property, implying $$\mathcal{D}(X_1 \oplus_p X_2) \leq \mathcal{D}(X_1).$$ Similarly, we can show that $\mathcal{D}(X_1 \oplus_p X_2) \leq \mathcal{D}(X_2).$ Therefore, combining both we get $\mathcal{D}(X_1 \oplus_p X_2) \leq \min \{ \mathcal{D}(X_1), \mathcal{D}(X_2)\}.$ The case $p= \infty$ follows by the same argument with some routine modifications. 
 \end{proof}

  To facilitate the subsequent arguments, we now recall the explicit form of the unique support functional at an arbitrary point of $S_{\ell_p^2}.$
  
 \begin{lemma}\label{lemma:supp}
 	Let $1<p<\infty.$ For $(x,y)\in S_{\ell_p^2}$, the support functional at $(x,y)$ is unique, namely $J(x,y)=\bigl\{f\bigr\} \subset (\ell_p^2)^*$, where
 	\[
 	f(u,v)=\bar{x}\,|x|^{p-2}\,u+\bar{y}\,|y|^{p-2}\,v, \quad \text{for any} \, (u,v) \in \ell_p^2.
 	\]
 \end{lemma}

%Observe that at $p=1,$ $(1+2^\frac{p}{q})^\frac{1}{p}-1 =1.$  Whenever $ 1< p < \infty,$ $(1+2^\frac{p}{q})^\frac{1}{p}-1 < 1.$ Therefore, whenever $ 1 < p < \infty,$ $ \mathcal{D}(X_1 \oplus_p X_2) <1.$ In the following theorem, we establishing an lower bound of $ \mathcal{D}(X_1 \oplus_p X_2)$, which leads us to concrete examples of spaces where the Daugavet number is strictly between $0$ and $1$.

We now present the  main theorems of this section, where we present an upper bound and lower bound of the Daugavet number under $p$-sum, where $1< p< \infty.$
	
	\begin{theorem}\label{p-sum}
	Let $X_1, X_2 $ be Banach spaces. Then  for any $ 1 < p < \infty$,
	 $$ p^{-\frac{1}{p}} q^{-\frac{1}{q}}  \bigg(\min \{ \mathcal{D}(X_1), \mathcal{D}(X_2)\}  \bigg)^2\leq \mathcal{D}(X_1 \oplus_p X_2) \leq \min \bigg\{p^{-\frac{1}{p}} q^{-\frac{1}{q}}, \mathcal{D}(X_1), \mathcal{D}(X_2)\bigg\},$$
	 where $ \frac{1}{p}+ \frac{1}{q}=1.$
\end{theorem}

\begin{proof}
	\textbf{Upper bound:} Following Proposition \ref{prop:p-sum}, $\mathcal{D}(X_1 \oplus_p X_2) \leq \min \{ \mathcal{D}(X_1), \mathcal{D}(X_2)\}.$ To obtain the required upper bound we need to show $\mathcal{D}(X_1 \oplus_p X_2) \leq p^{-\frac{1}{p}} q^{-\frac{1}{q}}.$
	
	Let $f\in S_{X_1^*}$, $u\in S_{X_2}$.  Define  $T : X_1 \oplus_p X_2 \to X_1 \oplus_p X_2$ by
	$$T(z_1,z_2)=(0,f(z_1)u). $$
	Clearly,$ \|T\|=1$ and $T$ is of rank $1.$ 
	Let $S: \ell_p^2 \to \ell_p^2$ be defined as $S(\alpha,\beta)=(0,\alpha)$.
	Let $z=(z_1,z_2)\in B_{X_1\oplus_pX_2}$ and $r_i=\|z_i\|$, so $(r_1,r_2)\in B_{\ell_p^2}$.
	For $t>0$, using $|f(z_1)|\le r_1$ and $\|u\|=1$,
	\[
	\|(I+tT)z\|^p=\|z_1\|^p+\|z_2+tf(z_1)u\|^p\le r_1^p+(r_2+tr_1)^p=\|(I+tS)(r_1,r_2)\|^p .
	\]
	Hence
	\begin{equation}\label{eq:red}
		\|I+tT\|\le\|I+tS\| \qquad \forall t > 0.
	\end{equation}
	Following Lemma \ref{lemma:derivative} we have 
	\begin{eqnarray}\label{limit}
		\lim_{t \to 0+} \frac{\|I+t S\|-1}{t} &=& \sup \{ \Re \, \phi(S): \phi \in J(I)\} \nonumber \\
		&=& \sup \{ \Re \, w: w \in V(\mathcal{L}(\ell_p^2), I, S)\}.
	\end{eqnarray}
	Since  $ V(\mathcal{L}(\ell_p^2), I, S) = \overline{\operatorname{conv}} W(S)$, therefore applying Lemma \ref{lemma:supp} we get that
		\begin{eqnarray}\label{limit-2}
	\sup \{ \Re \, w: w \in V(\mathcal{L}(\ell_p^2), I, S)\} &=& \sup \{ \Re \, w: w \in W(S)\} \nonumber \\
	&=& 	 \sup \{ \Re \, f(S(s_1, s_2)): (s_1, s_2) \in S_{\ell_p^2}, f \in J(s_1, s_2)\}  \nonumber\\
	&= & \sup \{ \Re \, f(0,s_1): (s_1, s_2) \in S_{\ell_p^2}, f \in J(s_1, s_2)\} \nonumber\\
	&=& \sup \{ \Re \, [\overline{s_2}|s_2|^{p-2} s_1] : |s_1|^p+|s_2|^p =1\} \nonumber\\
	&\leq &  \sup \{ |s_2|^{p-1} |s_1|: |s_1|^p+ |s_2|^p =1\}.
	\end{eqnarray}
%It is well known that ( see \cite{RS}),	\[	\operatorname{Ext} J(I) = \{ f \otimes x: x \in S_{\ell_p^2}, f \in S_{(\ell_p^2)^*},  f(x)=1\}= \{f \otimes x: f \in J(x), x \in S_{\ell_p^2}\},\]	where $f \otimes x (A)= f(Ax),$ for any $A \in \mathcal{L}(\ell_p^2).$
	Applying Young's Inequality, we have
	\[
	( p^\frac{1}{p} |s_1|)(q^{\frac{1}{q}} |s_2|^{p-1} ) \leq \frac{\big| p^\frac{1}{p} s_1\big|^p}{p} + \frac{ \big|q^{\frac{1}{q}} s_2^{p-1} \big|^q}{q} = |s_1|^p+ |s_2|^p =1.
	\]
	This implies 
	\begin{eqnarray}\label{young}
		|s_2|^{p-1} |s_1| \leq p^{-\frac{1}{p}} q^{-\frac{1}{q}}, \quad \text{when} \,  |s_1|^p+|s_2|^p=1.
	\end{eqnarray}
	Therefore, combining (\ref{limit}), (\ref{limit-2}) and (\ref{young}),  we get
		\begin{eqnarray*}
		\lim_{t \to 0+} \frac{\|I+t S\|-1}{t} =	\sup \{ \Re \, \phi(S): \phi \in J(I)\} \leq p^{-\frac{1}{p}} q^{-\frac{1}{q}}.
	\end{eqnarray*}
	Take $\varepsilon > p^{-\frac{1}{p}} q^{-\frac{1}{q}}.$ As $	\lim_{t \to 0+} \frac{\|I+t S\|-1}{t} < \varepsilon,$ there exists $t_0 > 0$ such that $$ \frac{\|I+t_0 S\|-1}{t_0} < \varepsilon \implies 
	\|I+t_0S\|<1+\varepsilon t_0.$$ By \eqref{eq:red} and from $\|t_0T\|=t_0$, we obtain
	\[
	\|I+t_0T\|<1+\varepsilon\,\|t_0T\| ,
	\]
	and $t_0T$ has rank one. So $X_1\oplus_pX_2$ fails the $\varepsilon$-Daugavet property for every $\varepsilon> p^{-\frac{1}{p}} q^{-\frac{1}{q}}$. In other words,  $\mathcal D(X_1\oplus_pX_2)\leq p^{-\frac{1}{p}} q^{-\frac{1}{q}}$.\\
	
\noindent	\textbf{Lower bound:}
 Assume that $\mathcal{D}(X_i)= \varepsilon_i $. % and $\varepsilon_1 \geq \varepsilon_2.$
		Let $T$ be a rank $1$ operator on $X_1 \oplus_p X_2$ such that $\|T\|=1.$ So, $Tz=\widetilde{x}\widetilde{f}(z),$ for any $z \in X_1 \oplus_p X_2,$  where $ \widetilde{x} \in S_{X_1 \oplus_p X_2}, \widetilde{f} \in S_{X_1^* \oplus_q X_2^*}.$    Suppose that $\widetilde{f}=(f_1, f_2) \in X_1^* \oplus_q X_2^*, \widetilde{x}=(x_1, x_2) \in X_1 \oplus_p X_2$.  For each $i \in \{1,2\}$, let $
		\widehat{f_i}=\frac{f_i}{\|f_i\|}$, whenever $f_i \neq 0,$ and $
		\widehat{x_i}=\frac{x_i}{\|x_i\|}$ whenever  $x_i \neq 0.$
		If $f_i=0$, we take $\widehat{f_i}$ to be an arbitrary element of $S_{X_i^*}$.
		Similarly, if $x_i=0$, we take $\widehat{x_i}$ to be an arbitrary element of $S_{X_i}$.

	Let $\delta > 0.$ 	Since for each $i$, $ \mathcal{D}(X_i)= \varepsilon_i$, following Theorem \ref{theorem:epsilon}, for $ \widehat{x_i}, \widehat{f_i}$ and $\delta$ there exists $y_i \in S_{X_i} $ and $y_i^* \in S_{X_i^*}$ such that 
	\begin{eqnarray}\label{eqn:D}
			\Re \, y_i^*(y_i) > 1- \delta \quad \text{and} \quad \Re \, [\widehat{f_i}(y_i) y_i^*(\widehat{x_i})] > \varepsilon_i - \delta.
	\end{eqnarray}
	Let $\mu_i \in \mathbb{K}, |\mu_i|=1 $ such that $ \mu_i \widehat{f_i}(y_i) = |\widehat{f_i}(y_i)| \geq 0.$ 	Since $|\mu_i\widehat{f_i}(y_i) |\leq 1,$ it is clear that 
		\begin{eqnarray}\label{eqn:E} 
		\Re \, [ \overline{\mu_i} y_i^*(\widehat{x_i})] \geq 	\mu_i\widehat{f_i}(y_i)  \Re \, [ \overline{\mu_i} y_i^*(\widehat{x_i})] =  \Re \, [\widehat{f_i}(y_i) y_i^*(\widehat{x_i})]  > \varepsilon_i -\delta.
	\end{eqnarray}
	Again as $|y_i^*(\widehat{x_i})| \leq 1,$ we obtain 
	\begin{eqnarray}\label{eqn:F}
	\mu_i  \widehat{f_i}(y_i)= 	| \widehat{f_i}(y_i) | \geq 	| \widehat{f_i}(y_i) | |y_i^*(\widehat{x_i})|  \geq \Re \, [\widehat{f_i}(y_i)  y_i^*(\widehat{x_i})] > \varepsilon_i -\delta.
	\end{eqnarray}
		Let us consider 	$\widetilde{y}= ( r_1 \mu_1 y_1, r_2 \mu_2 y_2) \in S_{X_1 \oplus_p X_2},$ where $r_1^p + r_2^p =1$ and $r_i > 0.$
	Then from the inequality  (\ref{eqn:F}), we get
	\begin{eqnarray}\label{eqn:G}
			\widetilde{f}(\widetilde{y}) = \sum_{j=1}^{2} r_j f_j (\mu_j y_j)= \sum_{j=1}^{2} r_j \|f_j\|\mu_j \widehat{f_j}(y_j)	> \sum_{j=1}^{2} r_j \|f_j\|(\varepsilon_j -\delta).
	\end{eqnarray}
	Let $ t > 0$ be fixed. Then
	\begin{eqnarray}\label{eqn:H}
		\| I+ t T\|^p  \geq \|(I + t T)\widetilde{y} \|^p & =& \| \widetilde{y} + t \widetilde{x} \widetilde{f}(\widetilde{y}) \|^p \nonumber\\
		& = & \| r_1 \mu_1 y_1 + t x_1 \widetilde{f}(\widetilde{y}) \|^p +  \| r_2 \mu_2 y_2 + t x_2 \widetilde{f}(\widetilde{y}) \|^p.
	\end{eqnarray}
	As $\overline{\mu_i} y_i^* \in S_{X_i^*},$	and following the inequality (\ref{eqn:E}) and (\ref{eqn:G}), we observe that 
	\begin{eqnarray}\label{eqn:I}
		\| r_i \mu_i y_i + t x_i \widetilde{f}(\widetilde{y}) \|
		& \geq & \Re \, \big[\overline{\mu_i}y_i^* \big(r_i \mu_i y_i + t x_i  \widetilde{f}(\widetilde{y}) \big) \big]\nonumber\\
		&=& r_i \Re \, y_i^*(y_i) + t \Re \,  [\overline{\mu_i}y_i^*(x_i)\widetilde{f}(\widetilde{y})]\nonumber\\
		& > & r_i(1-\delta) + t \widetilde{f}(\widetilde{y}) \, \Re\,  [ \overline{\mu_i}y_i^*(x_i)]\nonumber \\
		&=& r_i(1-\delta) + t \|x_i\| \widetilde{f}(\widetilde{y}) \, \Re \, [ \overline{\mu_i}y_i^*(\widehat{x_i}) ]\nonumber \\
		& > & r_i(1-\delta) + t \|x_i\| (\varepsilon_i -\delta) \widetilde{f}(\widetilde{y}) \,\nonumber \\
		&> & r_i(1-\delta) + t \|x_i\| (\varepsilon_i -\delta) \bigg(\sum_{j=1}^{2} r_j \|f_j\|(\varepsilon_j -\delta)\bigg).
		\end{eqnarray}
	Therefore, combining (\ref{eqn:H}) and (\ref{eqn:I}), we have 
		\begin{eqnarray*}
		\| I+ t T\|^p &>& \sum_{i=1}^{2} \bigg[   r_i(1-\delta) + t \|x_i\| (\varepsilon_i -\delta)  \bigg(\sum_{j=1}^{2} r_j \|f_j\|(\varepsilon_j -\delta)\bigg)\bigg]^p.
	\end{eqnarray*}
	This is true for any $\delta > 0.$ Considering  $\delta \to 0,$ we get
		\begin{eqnarray*}
		\| I+ t T\|^p & \geq & \sum_{i=1}^{2} \bigg[   r_i + t \|x_i\| \varepsilon_i  \bigg(\sum_{j=1}^{2} r_j \|f_j\|\varepsilon_j \bigg) \bigg]^p.\\
		& \geq & \sum_{i=1}^{2} \bigg[   r_i^p + p t r_i^{p-1}\|x_i\| \varepsilon_i  \bigg(\sum_{j=1}^{2} r_j \|f_j\|\varepsilon_j \bigg) \bigg]\\
		&=& (r_1^p+ r_2^p) + pt \bigg( \sum_{i=1}^{2} \varepsilon_i r_i^{p-1} \|x_i\| \bigg) \bigg(\sum_{j=1}^{2} r_j \|f_j\|\varepsilon_j \bigg).\\
		&=& 1+ pt \bigg( \sum_{i=1}^{2} \varepsilon_i r_i^{p-1} \|x_i\| \bigg) \bigg(\sum_{j=1}^{2} r_j \|f_j\|\varepsilon_j \bigg).
	\end{eqnarray*}
		Therefore
	\begin{eqnarray*}
		\lim_{t \to 0^+}  \frac{\|I+tT\|- 1}{t} &\geq & \lim_{t\to 0+} \frac{ \bigg[ 1+ pt \bigg( \sum_{i=1}^{2} \varepsilon_i r_i^{p-1} \|x_i\| \bigg) \bigg(\sum_{j=1}^{2} r_j \|f_j\|\varepsilon_j \bigg)\bigg]^{\frac{1}{p}}-1}{t}\\
		&=&  \bigg( \sum_{i=1}^{2} \varepsilon_i r_i^{p-1} \|x_i\| \bigg) \bigg(\sum_{j=1}^{2} r_j \|f_j\|\varepsilon_j \bigg).
	\end{eqnarray*}
	Take $ r_i= [ \frac{1}{p} \|f_i\|^q+ \frac{1}{q}\|x_i\|^p]^{\frac{1}{p}}  .$  Clearly, $r_1^p+ r_2^p= \frac{1}{p}+ \frac{1}{q}=1.$  
		As 
		\[r_i^p \geq \frac{1}{p} \|f_i\| ^q \implies r_i \geq \frac{1}{p^{\frac{1}{p}}} \|f_i\|^{\frac{q}{p}}
		\]
		 and  $ \|f_1\|^q+ \|f_2\|^q=1, $ we get 
	\begin{eqnarray}\label{eqn:J}
		\sum_{j=1}^2 r_j \|f_j\| \varepsilon_j \geq \frac{1}{p^{\frac{1}{p}}} \sum_{j=1}^2 \|f_j\|^{1+\frac{q}{p}}\varepsilon_j = p^{-\frac{1}{p}}\sum_{j=1}^2 \|f_j\|^{q} \varepsilon_j \geq p^{-\frac{1}{p}} \min \{ \varepsilon_1, \varepsilon_2\}.
	\end{eqnarray}
	Again similarly, 	 
	\[
	r_i^p \geq \frac{1}{q} \|x_i\|^p \implies r_i^{p-1} \geq  [ \frac{1}{q} \|x_i\|^p]^{\frac{p-1}{p}}=  [ \frac{1}{q} \|x_i\|^p]^{\frac{1}{q}}= \frac{1}{q^{\frac{1}{q}}} \|x_i\|^{\frac{p}{q}}.
	\] 
	Since $ \|x_1\|^p+ \|x_2\|^p=1, $ we get 
	\begin{eqnarray}\label{eqn:K}
		\sum_{i=1}^2 r_i^{p-1} \|x_i\|\varepsilon_i \geq \frac{1}{q^{\frac{1}{q}}} \sum_{i=1}^2 \|x_i\|^{1+\frac{p}{q}} \varepsilon_i= q^{-\frac{1}{q}}\sum_{i=1}^2 \|x_i\|^{p}\varepsilon_i \geq q^{-\frac{1}{q}} \min \{ \varepsilon_1, \varepsilon_2\}.
	\end{eqnarray}
	Combining the relations (\ref{eqn:J}) and (\ref{eqn:K}), we get
	\begin{eqnarray*}
		\lim_{t \to 0^+}  \frac{\|I+tT\|- 1}{t}  \geq   \bigg( \sum_{i=1}^{2} \varepsilon_i r_i^{p-1} \|x_i\| \bigg) \bigg(\sum_{j=1}^{2} r_j \|f_j\|\varepsilon_j \bigg)  \geq p^{-\frac{1}{p}} q^{-\frac{1}{q}} (\min \{ \varepsilon_1, \varepsilon_2\})^2.
	\end{eqnarray*}
	Let $C_{p}= p^{-\frac{1}{p}} q^{-\frac{1}{q}} (\min \{ \varepsilon_1, \varepsilon_2\})^2.$
	Following Lemma \ref{lemma:derivative}, we get 
	\[
	\sup_{\phi \in J(I)} \Re \, (\phi(T))  =  \lim_{t \to 0^+}  \frac{\|I+tT\|- 1}{t}\geq C_p \|T\|.
	\]
	This is true for any rank $1$ operator $T$ with $\|T\|=1$. For any $\mu \in \mathbb{K}$ with $ |\mu |=1,$ we get $ \mu T $ also be rank $1$. Therefore,
	\[
	\sup_{\phi \in J(I)} \Re \, (\mu \phi(T)) \geq C_p \|T\|.
	\]
	Hence following Theorem \ref{functional}, $ I \perp_{SB}^{C_p} T.$ Therefore, from Theorem \ref{theorem:epsilon}, we get  $X_1 \oplus_p X_2$ has the $C_p$-Daugavet property. In other words, 
	$$\mathcal{D}(X_1 \oplus_p X_2) \geq C_p = p^{-\frac{1}{p}} q^{-\frac{1}{q}} \big(\min\{ \mathcal{D}(X_1), \mathcal{D}(X_2)\} \big)^2.$$
This completes the proof of the theorem.
			\end{proof}
	
Whenever, both $X_i$ have the Daugavet property,i.e., $\mathcal{D}(X_i)=1,$ the above theorem provides exact value of $\mathcal{D}(X_1 \oplus_p X_2).$
	
\begin{cor}\label{exact}
		Let $X_1, X_2 $ be Banach spaces satisfying the Daugavet property. Then  for any $ 1 < p < \infty$,
	$$  \mathcal{D}(X_1 \oplus_p X_2) = p^{-\frac{1}{p}} q^{-\frac{1}{q}}< 1.$$
\end{cor}
	
Let us consider  the map $\psi: (1, \infty) \to [0,1]$ such that  $\psi(p)=p^{-1/p}q^{-1/q}$.  As $\psi$ is continuous on $(1, \infty),$ by a simple computation we can show that $\psi(1,\infty)= [\frac{1}{2},1).$ Observe that $\psi(2)=\frac{1}{2}.$
Therefore applying Corollary \ref{exact}, we  obtain the following.

\begin{cor}\label{cor:range}
	For every $\delta\in[\frac12,1]$ there exists a Banach space $X$ with $\mathcal D(X)=\delta$.
\end{cor}

	\begin{example}
	As the space $C[0,1]$ satisfies the  Daugavet property, following Corollary \ref{exact}, the space $X= C[0,1] \oplus_2 C[0,1]$ satisfies the  $\frac{1}{2}$-Daugavet property. However $X$ does not have the Daugavet property.
\end{example}
	
	\begin{theorem}\label{infty}
		Let $X_1, X_2$ be Banach spaces. Then 
		\begin{itemize}
			\item [(i)] $\mathcal{D}(X_1 \oplus_\infty X_2) = \min \{ \mathcal{D}(X_1), \mathcal{D}(X_2)\}.$
			\item [(ii)]  $\mathcal{D}(X_1 \oplus_1 X_2)= \min \{ \mathcal{D}(X_1), \mathcal{D}(X_2)\}.$
		\end{itemize}
	\end{theorem}
	
	\begin{proof}
(i) Let $\varepsilon_0= \mathcal{D}(X_1) \leq \mathcal{D}(X_2).$  Following Proposition \ref{prop:p-sum}, we already have $\mathcal{D}(X_1 \oplus_\infty X_2) \leq \min \{ \mathcal{D}(X_1), \mathcal{D}(X_2)\}= \varepsilon_0.$ So, to complete the proof we need to show that $X_1 \oplus_\infty X_2$ has the $\varepsilon_0$-Daugavet property.

 Let $\widetilde{x} =(x_1, x_2) \in S_{X_1 \oplus_\infty X_2}$, $\widetilde{f}= (f_1, f_2) \in S_{X_1^* \oplus_1 X_2^*}$ and $\delta > 0.$
	So,  $$\max \{ \|x_1\|, \|x_2\|\}=1 \quad \text{and} \quad \|f_1\|+ \|f_2\|=1.$$
	 Without loss of generality let us assume that $\|x_1\|=1.$

Let $g= \frac{f_1}{\|f_1\|},$ when $f_1 \neq 0$,  and let $g$ be any element of $S_{X_1^*} $ if $f_1 =0.$
	As $X_1$ has the $\varepsilon_0$-Daugavet property,  following Theorem \ref{theorem:epsilon}, there exists $y_1 \in S_{X_1}, y_1^* \in S_{X_1^*}$ such that 
	\[
	\Re \, y_1^*(y_1) > 1- \frac{\delta}{2} \quad \text{and} \, \Re\,[g (y_1) y_1^*(x_1)]> \varepsilon_0 - \frac{\delta}{2}.
	\]
As $|g(y_1)| \leq 1,$ we 	observe that 
$$|y_1^*(x_1)| \geq |g (y_1) y_1^*(x_1)| \geq  \Re\,[g (y_1) y_1^*(x_1)]> \varepsilon_0 - \frac{\delta}{2}.$$
	Take $y_2 \in S_{X_2}$ such that $ f_2(y_2)\geq  (1- \frac{\delta}{2})\|f_2\|$ and take $\mu \in \mathbb{K}$ such that $\mu y_1^*(x_1)= |y_1^*(x_1)|.$ Then clearly, $\widetilde{y}= (y_1, \mu y_2) \in X_1 \oplus_\infty X_2$ and $\widetilde{y}^*= (y_1^*, 0) \in X_1^* \oplus_1 X_2^*$ such that $\|(y_1, \mu y_2)\|_\infty=1 $ and $\|(y_1^*, 0)\|_1=1.$ 
	Therefore, 
	$\Re \, \widetilde{y}^*(\widetilde{y})= \Re \, y_1^*(y_1)> 1 - \frac{\delta}{2}>1 -\delta$. Moreover, 
	\begin{eqnarray*}
		\Re\,[ \widetilde{f} (\widetilde{y}) \widetilde{y}^*(\widetilde{x})] = \Re \,[ f_1(y_1)+ \mu f_2(y_2)]y_1^*(x_1)& =& \Re \, f_1(y_1) y_1^*(x_1)+ \Re \, \mu f_2(y_2) y_1^*(x_1)\\
		&>& (\varepsilon_0 - \frac{\delta}{2})\|f_1\|+ (1 -\frac{\delta}{2}) \|f_2\||y_1^*(x_1)|\\
		& > & (1- \frac{\delta}{2})(\varepsilon_0 - \frac{\delta}{2})\|f_1\|+ (\varepsilon_0 - \frac{\delta}{2}) (1- \frac{\delta}{2}) \|f_2\|\\
		&=&  (1- \frac{\delta}{2}) (\varepsilon_0 - \frac{\delta}{2})\\
		&=& \varepsilon_0 - \frac{\delta}{2} \varepsilon_0 - \frac{\delta}{2} + (\frac{\delta}{2})^2\\
		&> & \varepsilon_0- \delta.
	\end{eqnarray*} 
	
Following Theorem \ref{theorem:epsilon}, we conclude $X_1 \oplus_\infty X_2$ has the $\varepsilon_0$-Daugavet property.\\

(ii) 	Following Proposition \ref{prop:p-sum},	we only need to show $\mathcal{D}(X_1 \oplus_1 X_2) \geq \min \{ \mathcal{D}(X_1), \mathcal{D}(X_2)\}.$ 
Let $\varepsilon_0= \mathcal{D}(X_1) \leq \mathcal{D}(X_2).$  To complete the proof we need to show that $X_1 \oplus_1 X_2$ has the $\varepsilon_0$-Daugavet property. Let $\widetilde{x} =(x_1, x_2) \in S_{X_1 \oplus_1 X_2}$, $\widetilde{f}= (f_1, f_2) \in S_{X_1^* \oplus_\infty X_2^*}$ and $\delta > 0.$
So,  $\max \{ \|f_1\|, \|f_2\|\}=1 $ and $\|x_1\|+ \|x_2\|=1.$ Without loss of generality let us assume that $\|f_1\|=1.$

  Let $u= \frac{x_1}{\|x_1\|},$ when  $x_1 \neq 0$ and take $u$ be any element of $S_{X_1}$ when $x_1 =0.$
As $X_1$ has the $\varepsilon_0$-Daugavet property,  following Theorem \ref{theorem:epsilon}, there exists $y_1 \in S_{X_1}, y_1^* \in S_{X_1^*}$ such that 
\[
\Re \, y_1^*(y_1) > 1-\delta \quad \text{and} \, \Re\,[f_1 (y_1) y_1^*(u)]> \varepsilon_0 - \delta.
\]
Observe that $$|f_1(y_1)| \geq |f_1(y_1) y_1^*(u)| \geq  \Re\,[f_1 (y_1) y_1^*(u)]> \varepsilon_0 - \delta.$$
Take $y_2^* \in S_{X_2^*}$ such that $ y_2^*(x_2)= \|x_2\|$ and take $\mu \in \mathbb{K}$ such that $\mu f_1(y_1)= |f_1(y_1)|.$ Then clearly, $\widetilde{y}= (y_1, 0) \in X_1 \oplus_1 X_2$ and $\widetilde{y}^*= (y_1^*, \mu y_2^*) \in X_1^* \oplus_\infty  X_2^*$ such that $\|(y_1, 0)\|_1=1 $ and $\|(y_1^*, \mu y_2^*)\|_\infty=1.$ Therefore, 
$$\Re \, \widetilde{y}^*(\widetilde{y})= \Re \, y_1^*(y_1)> 1 -\delta$$. Moreover, 
\begin{eqnarray*}
	\Re\,[ \widetilde{f} (\widetilde{y}) \widetilde{y}^*(\widetilde{x})] = \Re \, f_1(y_1) [y_1^*(x_1)+ \mu y_2^*(x_2)] &=& \Re \, f_1(y_1) y_1^*(x_1)+ \Re \, \mu f_1(y_1) y_2^*(x_2)\\
	&=&\|x_1\| \Re \, f_1(y_1)y_1^*(u) +  \|x_2\||f_1(y_1)|\\
	& > & (\varepsilon_0 - \delta)\|x_1\|+ (\varepsilon_0 - \delta)  \|x_2\|\\
	&=& \varepsilon_0 - \delta.
\end{eqnarray*} 
Therefore,	following Theorem \ref{theorem:epsilon}, we conclude $X_1 \oplus_1 X_2$ has the $\varepsilon_0$-Daugavet property. This completes the theorem.
	 	\end{proof}
	 	
	 	\begin{remark}
	 		A similar study of $\ell_1$- and $\ell_\infty$-sums has been carried out for the
	 		Daugavet index in \cite{M}, where it is shown that
	 		\[
	 		\operatorname{daug}(X_1\oplus_1 X_2)=\operatorname{daug}(X_1\oplus_\infty X_2)
	 		=\min\{\operatorname{daug}(X_1),\operatorname{daug}(X_2)\}.
	 		\]
	 		Although the statements look identical, the two invariants are not the same
	 		(see Corollary~\ref{dense} and Corollary~\ref{different} in the next section), so
	 		Theorem~\ref{infty} is not a consequence of the corresponding result in
	 		\cite{M}. Moreover, our approach relies on the characterization of the
	 		$\varepsilon$-Daugavet property established in Theorem~\ref{theorem:epsilon},
	 		which makes our proof quite different from the one suggested  for the
	 		Daugavet index  (see \cite{M, MP00}). We also note that, to the best of our knowledge, the 	corresponding study of $\ell_p$-sums with $1<p<\infty$ has not been carried out
	 		for the Daugavet index.
	 	\end{remark}
	 	
	 %	\begin{remark}	Let $\{ X_n\}_{n \in \mathbb{N}}$ be a countable collection of Banach spaces, and let 	\begin{eqnarray*}			\oplus_0 X_n = \{ \widetilde{x}=(x_1, x_2, \ldots) : x_n \in X_n, \lim x_n \to 0\}, \\			\oplus_1 X_n= \{\widetilde{x}=(x_1, x_2, \ldots) : x_n \in X_n, \sum \|x_n\| < \infty\}. 		\end{eqnarray*}	Following the proof of the above theorem, we can show that 	\begin{eqnarray*}	\mathcal{D}(	\oplus_0 X_n) = \inf_{n \in \mathbb{N}} \mathcal{D}(X_n)	\end{eqnarray*}	\end{remark}
	 
	 Let us now present some immediate corollaries of Theorem \ref{infty}.
	
\begin{cor}
		Let $K$ be a locally compact Hausdorff space and $X$ be a Banach space. Then 
		\begin{itemize}
			\item[(i)] If  $K$ has isolated points, then $\mathcal{D}(C_0(K, X))\leq \mathcal{D}(X ).$
			\item[(ii)] If $K$ has finitely many and at least one isolated points, then $\mathcal{D}(C_0(K, X))= \mathcal{D}(X).$
			\item[(iii)] If $K$ is perfect ,i.e., does not have any isolated points, then  $\mathcal{D}(C_0(K, X))=1.$
		\end{itemize}
	\end{cor}
	
		\begin{proof}
		(i): Let $k_0$ be an isolated point of $K$. Then it is easy to see that $C_0(K, X)$ can be decomposed as $$ C_0(K, X) \cong X \oplus_\infty C_0(K \setminus \{k_0\}, X).$$ Following Proposition \ref{prop:p-sum}, $ \mathcal{D}(C_0(K, X)) \leq \mathcal{D}(X).$
		%	$T: C_0(K, X) \to C_0(K, X)$ by $T((x, f))=  (x_0, f_0)(x^*, \phi)(x, f)$, for any $(x,f) \in X \oplus_\infty C_0(K \setminus \{k_0\}, X).$ Now 	$$T((x, f))=  (x_0, f_0)(x^*, \phi)(x, f)=  [ x^*(x)+ \phi(f)](x_0, f_0) $$
		
		(ii) Following Theorem \ref{infty}, it follows immediately.
	
		(iii) This follows from \cite[Th. 3.4.11]{KMZW}.
	\end{proof}
	
	\begin{remark}
		Let  $K$ be a locally compact Hausdorff space and $X$ be a Banach space.  Moreover, when $K$ has finitely many isolated points, then $C_0(K, X)$ has Daugavet property if and only if 	$X$ has Daugavet property.
	\end{remark}

	\begin{cor}
		Let $K$ be a locally compact Hausdorff space and $X$ be a Banach space. Then 
			\begin{itemize}
			\item[(i)] If  $K$ has isolated points, then $\mathcal{D}(C_0(K))=0.$
			\item[(ii)] If $K$ is perfect, i.e., does not have any isolated points, then  $\mathcal{D}(C_0(K))=1.$
		\end{itemize}
	\end{cor}

	%	\begin{theorem}\label{1-sum}	Let $X, Y$ be Banach spaces. Then $\mathcal{D}(X_1 \oplus_1 X_2)= \min \{ \mathcal{D}(X_1), \mathcal{D}(X_2)\}.$	\end{theorem}
	
%	\begin{proof}	\end{proof}

	\begin{cor}
		Let $( \Omega, \Sigma, \mu)$ be a measure space and $X$ be a Banach space. Then the following holds: 
		\begin{itemize}
			\item [(i)] If $( \Omega, \Sigma , \mu)$ is non-atomic, then $\mathcal{D}(L_1(\mu, X))=1$
			\item[(ii)] If  $( \Omega, \Sigma , \mu)$ has an atom of finite-measure then $\mathcal{D}(L_1(\mu, X)) \leq \mathcal{D}(X).$
				\item[(iii)] If  $( \Omega, \Sigma , \mu)$ has only  finitely many and at least one atoms of finite-measure then $\mathcal{D}(L_1(\mu, X)) = \mathcal{D}(X).$
			\end{itemize}	\end{cor}
		
		\begin{proof}
			(i) follows from \cite[Th. 3.4.4]{KMZW}. 
			
			(ii) Let $A \in  \Omega$ be an atom with $0< \mu(A)< \infty,$  then $L_1(\mu, X)$ can be decomposed as 
			\[
			L_1(\mu, X) \cong X \oplus_1 L_1(\mu |_{\Omega\setminus A }, X).
			\]
			Following Proposition \ref{prop:p-sum}, $\mathcal{D}(L_1(\mu, X))\leq \mathcal{D}(X).$
			
			(iii) Let $S$ be the set of all atoms of $\Omega$ with finite measure and $S$ is finite.  By the same decomposition and using Theorem \ref{infty} , we obtain that 
			\[
			\mathcal{D}(L_1(\mu, X))= \min \{ \mathcal{D}(X), \mathcal{D}( L_1(\mu |_{\Omega\setminus S }, X))\}.
			\]
			As $\Omega \setminus S$ is non-atomic, then $\mathcal{D}( L_1(\mu |_{\Omega\setminus S }, X))=1$ and hence $	\mathcal{D}(L_1(\mu, X))=  \mathcal{D}(X).$
		\end{proof}
		
		\begin{cor}
			Let $( \Omega,\Sigma, \mu)$ be a measure space and $X$ be a Banach space. Then the following holds: 
		\begin{itemize}
			\item [(i)] If $( \Omega, \Sigma, \mu)$ is non-atomic, then $\mathcal{D}(L_1(\mu))=1$
			\item[(ii)] If  $( \Omega, \Sigma, \mu)$ has an atom of finite-measure then $\mathcal{D}(L_1(\mu))=0.$
			\end{itemize}	
		\end{cor}
	%%%%%%%%%%%%%%%%%%%%%%%%%%%%%%%%%%%%%%%%%%%%%%%%%%%%%%%%%%%%%%%%%%%%%%%%%%%%%%%%%%%%%%%%%%%%
	\vspace{.5cm}

	\noindent	\textbf{A. Finite-dimensional Banach spaces with $\mathcal{D}(X)=0$:}

We start with the easy observation, which also serve a sufficient condition for Banach spaces with $\mathcal{D}(X)=0.$

\begin{prop}\label{projection}
	Let $X$ be a Banach space with $\dim X \geq 2.$ Suppose there exists a rank $1$ operator $P \in \mathcal{L}(X)$ with $P^2=P$ and $ \|I -P\| =1.$ Then $\mathcal{D}(X) =0.$
\end{prop}

\begin{proof}
	Since $P$ is  a non-zero projection, $\|P \| \geq 1.$ Consider $T =-P.$ Then for any $\varepsilon > 0$,
	\[
	\|I +T\|=\|I-P\|=1 < 1+ \varepsilon \|T\|.
	\]
	So, $X$ fails to have $\varepsilon$-Daugavet property for any $\varepsilon> 0,$ therefore $\mathcal{D}(X)=0.$ 
\end{proof}

We next characterize the finite-dimensional real Banach spaces with $\mathcal{D}(X)=0.$

\begin{theorem}\label{D(X)=0}
	Let $X$ be a finite-dimensional real Banach space with $\dim X\geq2$. Then the following are equivalent:
	\begin{itemize}
		\item[(i)] $\mathcal D(X)=0$
	\item[(ii)] there exist a hyperspace $Y$ of $X$ and $x\in X\setminus\{0\}$ with $Y\perp_B x$
			\item[(iii)] there exists a hyperspace $Y$ of $X$ and a norm $1$ projection from $X$ onto $Y$.
	\end{itemize}
\end{theorem}

\begin{proof}

	(i) $\implies$ (ii): Let $\mathcal{D}(X)=0.$ This means for any $n \in \mathbb{N}$,  there exists rank $1$ operator $T_n \in \mathcal{L}(X)$ such that $$ \|I + T_n\| < 1+ \frac{1}{n}\|T_n\| .$$ Suppose that $x_n \in S_X, x_n^* \in S_{X^*}$ and $t_n > 0$ such that  each $T_n (u) =t_n  x_n^* (u) x_n, $ for any $u \in X.$ Clearly, $\|T_n\|= t_n.$ As $S_X$ and $S_{X^*}$ both compact, passing to a subsequence we assume $x_n \to x, x_n^* \to x^*,$ where $\|x\|=\|x^*\|=1.$
	Let 
	\[
	\Pi(X) = \{(z, z^*) \in S_X \times S_{X^*}: z^*(z)=1\}.
	\]
	For any $(z, z^*) \in \Pi(X),$ we get 
	\[
	 1+ t_n x_n^*(z) z^*(x_n) = z^*( (I+ T_n)z) \leq \|I+ T_n\| < 1+ \frac{1}{n} t_n,
	\]
	consequently, $x_n^*(z) z^*(x_n)< \frac{1}{n}.$ Letting $n \to \infty,$ 
	\begin{eqnarray}\label{Pi}
		x^*(z) z^*(x) \leq 0, \quad \text{for any } \, (z, z^*) \in \Pi(X).
	\end{eqnarray}
	Let $ f \in J(x),$ so $(x,f) \in  \Pi(X).$ Therefore, $x^*(x)f(x) \leq 0 \implies x^*(x) \leq 0.$ 
	
	We claim that $x^*(x) < 0.$ 
 Suppose on the  contrary that $x^*(x)=0$. Since $x^*\neq 0$, choose $w\in X$ with $x^*(w)>0$. For $s\geq0$ let $u_s=w+sx$. Then
	\[
	x^*(u_s)=x^*(w)+s x^*(x)=x^*(w)>0,
	\]
	so $u_s\neq 0$. 
	Let $f_s \in J(u_s),$ so $\big( \frac{u_s}{\| u_s\|}, f_s \big) \in \Pi(X).$  Applying (\ref{Pi}) we get $ x^*(\frac{u_s}{\|u_s\|}) f_s( x ) \leq 0.$ Since $x^*(u_s) > 0,$ we have $f_s(x) \leq 0.$  Therefore for any $s \geq 0,$ 
	\begin{eqnarray*}\label{upper}
		\|u_s\|= 	\|w+ sx\| = f_s(w)+ sf_s(x) \leq f_s(w) \leq \|w\|.
	\end{eqnarray*}
		On the other hand, for any $s > 2\|w\|,$
			\begin{eqnarray*}\label{lower}
			\|u_s\|= 	\|w+sx\|\geq s\|x\|-\|w\|=s-\|w\|> \|w\|.
		\end{eqnarray*}
This is a contradiction.  Hence $x^*(x) \neq 0,$ therefore $x^*(x)<0.$

Let $Y = \ker x^*$.  We want to show that $Y \perp_B x.$ Let $ y \in Y.$
For $n \in \mathbb{N},$ let $y_n= y+ \frac{1}{n}x.$ We have 
\[
x^*(y_n)= x^*(y+ \frac{1}{n}x)=\frac{1}{n} x^*(x)<0,
\]
so $y_n \neq0$. Let $g_n \in J(y_n).$ 
As $\big(\frac{y_n}{\|y_n\|}, g_n \big) \in \Pi(X),$ applying (\ref{Pi}),  we get  
$x^*\big( \frac{y_n}{\|y_n\|} \big) g_n(x) \leq 0.$  Since $x^*(y_n) < 0,$ we have $g_n(x) \geq 0.$
As $S_{X^*}$ is compact, by letting $n \to \infty,$  $ g_n \to g \in S_{X^*}.$ Therefore,
\[
g(y) = \lim g_n( y_n) = \lim g_n( y+ \frac{1}{n} x ) =  \lim \|y+ \frac{1}{n}x \| = \|y\|.
\]  
So, $ g \in J(y)$ and as $g_n(x) \geq 0 \implies g(x) \geq 0.$ Again, for each $n \in \mathbb{N},$ assume $ v_n = y - \frac{1}{n}x.$ Let $h_n \in J(v_n)$ and from compactness $ h_n \to h \in S_{X^*}.$ Proceeding the similar arguments given above we get $ h \in J(y)$ and $h(x) \leq 0.$ 

%Let $ t = \frac{g(x)}{g(x)- h(x)} > 0.$ As $g, h \in J(y),$ it is clear that $\widetilde{f}= (1-t) g + t h \in J(y).$  
As $J(y)$ is convex and contains $g,h$ with $g(x)\geq 0\geq h(x)$, there exists $\widetilde{f} \in J(y)$ with $\widetilde{f}(x)=0$. Following Corollary \ref{J}, we get  $y\perp_B x.$
 Hence $Y\perp_B x$.\\

(ii) $\implies$ (iii): 
Suppose $x\neq 0$ and $Y\perp_B x$. Then $x\notin Y$. As $Y$ is a hyperspace, every $z\in X$ can be written uniquely as $z=y+\alpha x$ with $y\in Y$, $\alpha\in\mathbb R$. Define $P:X\to Y$ by $P(y+\alpha x)=y$. Then $P$ is a nonzero projection onto $Y$, so $\|P\|\geq1$. Since $Y\perp_B x$,
\[
\|y+\alpha x\|\ge\|y\|=\|P(y+\alpha x)\|,
\]
so $\|P\|\le 1$. Hence $\|P\|=1$, which gives (iii).\\

(iii) $\implies$ (i): Suppose that $ P_0: X \to Y$ is a norm one projection. Let $P= I-P_0$. Clearly, $P$ is rank $1$ projection. As $ \|I-P\|= \|P_0\|=1,$ following  Proposition \ref{projection}, we get that $\mathcal{D}(X)=0.$ This completes the theorem.
\end{proof}

\begin{remark}
Recall that,	a subspace $Y$ of $X$ is called \emph{anti-coproximinal} if there is no $x\in X\setminus Y$ such that $Y\perp_B x$,  this notion was introduced in \cite{SGSP24}. Recall that $Y$ is $1$-complemented if there exists a norm one projection from $X$ onto $Y$. If $Y$ is a proper $1$-complemented subspace, then $Y\perp_B x$ for any nonzero $x\in\ker P$, so $Y$ is not anti-coproximinal. Hence, in general, anti-coproximinal implies not $1$-complemented. The converse need not hold: $Y\perp_B x$ only yields a norm one projection from $ span \{ Y, x\}$ onto $Y$, and this need not extend to a norm one projection on all of $X$. However, when $Y$ is a hyperspace we have $span \{ Y, x\}=X$ for every $x\notin Y$, and the two notions coincide: a hyperspace is anti-coproximinal if and only if it is not $1$-complemented. Consequently, Theorem~\ref{D(X)=0} says that for a finite dimensional real Banach space $X$,
	
	\emph{$\mathcal D(X)>0$ if and only if every hyperspace of $X$ is anti-coproximinal, if and only if no hyperspace of $X$ is $1$-complemented.} 
	
		For a detailed study of anti-coproximinal subspaces, the reader is referred to \cite{ GPSS,  SGSP24,SGSP26}.
\end{remark}

For the case $\dim X=2,$ observe that every one-dimensional subspace is an $1$-complemented subspace and thereby, $\mathcal{D}(X)=0.$

As an application of this above characterization, we guarantee the existence of finite-dimensional space $X$ with $\mathcal{D}(X)> 0.$ For this we recall the following theorem by Bosznay and Garay \cite{BG86}.

\begin{theorem}
	Let $X$ be an $n$-dimensional real vector space with $n\geq3$, and let $N(X)$ be the set of all norms on $X$. Then the set 
	\begin{eqnarray*}
		N_1(X)=  \qquad \qquad \qquad \qquad \qquad \qquad \qquad \qquad\\ \{ \|\cdot\|\in N(X): \text{for every projection}\,  P: X \to X, P \neq I, \dim \mathcal{R}(P) > 1 \implies \|P\|> 1 \}
	\end{eqnarray*}
	 is open and dense in $N(X)$. Here $\mathcal{R}(P)$ is the range set of $P.$
\end{theorem}

Let $N(X)$ be the set of all norms on $X$ and the set 
\[
H(X) = \{ \|\cdot\|\in N(X): \text{there exists no} \, 1\, \text{-complemented hyperspace of }\, X \}. 
\]
 The Bosznay-Garay condition demands $\|P\|>1$ for all ranks $2\le\dim\mathcal R(P)\le n-1$, while $H(X)$ only demands it for rank $n-1$. Hence $ N_1(X) \subseteq H(X)$, and so $H(X)$ is  also dense in $N(X)$.  From Theorem~\ref{D(X)=0}, $H(X)$ is exactly the set of norms with $\mathcal{D}(X)>0$. We therefore obtain the following.

\begin{cor}\label{dense}
		Let $X$ be an $n$-dimensional real vector space with $n\geq3$, and let $N(X)$ be the set of all norms on $X$.
 The set of norms on $X$ for which $\mathcal{D}(X)>0$ contains an open and dense subset of the set $N(X)$.\\
 In other words, the set of all norms where $\mathcal{D}(X)=0$ is a nowhere dense set in $N(X).$
\end{cor}

\begin{cor}
	For every $n\geq3$ there exist $n$-dimensional real Banach spaces $X$ with $\mathcal D(X)>0$.
\end{cor}

\begin{remark}
For explicit examples of finite-dimensional spaces $X$ with $\mathcal{D}(X)>0$,
we refer the readers to the study of \emph{shady spaces} in \cite{E}. In
\cite[Th.~1.2]{E}, an explicit three-dimensional space $X$ is constructed in
which every rank-$2$ projection has norm strictly greater than $1$. By
Theorem~\ref{D(X)=0}, it follows that $\mathcal{D}(X)>0$ for this space.
\end{remark}

As a consequence of Theorem \ref{infty} and Corollary \ref{dense}, there exist infinite-dimensional Banach spaces $X$ for which $\mathcal{D}(X)>0$ while $\operatorname{daug}(X)=0$. Thus, the two invariants can differ even in the infinite-dimensional setting. The following corollary further illustrates this distinction through the $\ell_1$  and  $\ell_\infty $-sums of Banach spaces.

\begin{cor}\label{different}
	Let $X$ be a finite-dimensional real Banach  space with $\dim X \geq 3$ and $\mathcal{D}(X)> 0.$ Suppose that  $Y$ is a real Banach space with the Daugavet property. Then 
	\begin{itemize}
		\item [(i)] $\mathcal{D}(X \oplus_\infty Y) > \operatorname{daug}(X \oplus_\infty Y) =0.$
		\item [(ii)] $\mathcal{D}(X \oplus_1 Y) >  \operatorname{daug}(X \oplus_1 Y) =0.$
	\end{itemize}
\end{cor}

\begin{proof}

	Let $Z$ denote either $X\oplus_1 Y$ or $X\oplus_\infty Y.$
	Consider the projection $P:Z\to Z$ defined by
	$P(x,y)=(x,0)$ for every $(x,y)\in Z.$ Clearly, $P$ is a finite-rank operator and hence compact. Moreover, $\|P\|=\|I-P\|=1.$ Taking $T=-P,$ we obtain
	\[
	\|I+T\|=\|I-P\|=1,
	\]
	which implies that $\operatorname{daug}(Z)=0.$
	
	On the other hand, by Theorem \ref{infty},
	\[
	\mathcal{D}(Z)=\min\{\mathcal{D}(X),\mathcal{D}(Y)\}
	=\mathcal{D}(X)>0,
	\]
	since $Y$ has the Daugavet property and hence $\mathcal{D}(Y)=1.$ This completes the proof.
\end{proof}
\vspace{0.5cm}

\noindent	\textbf{B. Connection between $\mathcal{D}(X)=0$ and local symmetric points:}

We next investigate a sufficient condition for $\mathcal{D}(X)=0$ in terms of left symmetric points. In particular, we show that  the existence of a non-zero left symmetric point forces $\mathcal{D}(X)=0$.

Recall that Birkhoff-James orthogonality is not symmetric in general. Therefore, the notions of left and right symmetric points were introduced in \cite{S1} as follows.

\begin{definition}
	An element $x\in X$ is called a \emph{left symmetric point} if $x\perp_B y$ implies $y\perp_B x$ for every $y\in X$. Similarly, $x$ is called a \emph{right symmetric point} if $y\perp_B x$ implies $x\perp_B y$ for every $y\in X$. 	A point is called \emph{symmetric} if it is both left symmetric
	and right symmetric.
\end{definition}
These local symmetric points have been a well studied concept for last few years, due to its importance in understanding the geometry of the space and its invariance property under the surjective isometry. We refer to the readers to \cite{BRS, S1, PSS,  SSP, SRBB, S26}, for more information about it. 

\begin{theorem}\label{left}
	Let $X$ be a Banach space and let $x_0 \in S_X$ be a left symmetric point. Then  there exists a rank $1$ projection $P$ on $X$ with $ \|I -P\| =1.$ Consequently, $\mathcal{D}(X)=0.$
\end{theorem}

\begin{proof}
	Let $ f \in J(x_0)$ and let $P: X \to X$ be defined as
	\[
	Pz = f(z) x_0, \quad \text{for any} \, z \in X.
	\]
	Clearly, $P^2=P$ and $P$ is rank one. Since $I-P$ is also a non-zero projection, we have $\|I-P\| \geq 1.$ Let $z \in X$ and $h = z- f(z)x_0.$ Clearly, $f(h)=0.$ Therefore, from Corollary \ref{J}, $x_0 \perp_B h.$ As $x_0$ is left symmetric, we get $h \perp_B x_0$.  In other words, $\|h + \lambda x_0 \| \geq \|h\|,$ for any $\lambda \in \mathbb{K}.$  Observe that 
	\[
	\|(I-P) z\|= \|z- f(z) x_0\| =\|h\| \leq \|h + f(z) x_0\| = \|z\|.
	\]
	So, $\|I-P\| =1.$ Moreover, by applying Proposition \ref{projection}, we get $\mathcal{D}(X)=0.$
\end{proof}

\begin{cor}
		Let $X$ be a  reflexive Banach space such that $\mathcal{D}(X) > 0.$ Then $X$ and $X^*$ both do not have any non-zero left symmetric point. 
\end{cor}

Combining Corollary \ref{dense} and Theorem \ref{left} we obtain the following result.

\begin{cor}
	Let $X$ be a real finite-dimensional Banach space with $ \dim X \geq 3.$ Then the set of all norms on $X$ which has a non-zero left symmetric point is a nowhere dense set in the set of all norms on $X$.
\end{cor}

Finally, we record some consequences for the classical sequence spaces. This follows from the fact that the space $\ell_p$ and $\ell_p^n$ has non-zero left symmetric points, whenever $ 1 <p \leq \infty$ (see \cite{BRS}).

\begin{cor}
	The following assertions hold:
	\begin{itemize}
		\item[(i)] $\mathcal{D}(\ell_p^n)=0$ for every
		$1\leq p\leq\infty$.
		\item[(ii)] $\mathcal{D}(\ell_p)=0$ for every
		$1<p<\infty$.
	\end{itemize}
\end{cor}

\section*{Acknowledgement:}
  Shamim Sohel would like to thank ANRF, Govt. of India, for the financial support in the form of National Post Doctoral Fellowship (File No.: PDF/2025/001669) under the mentorship of Dr. Surjit Kumar. Debmalya Sain delightfully acknowledges the support of ANRF-ECRG for the project ``Applications of the norm attainment problem in the geometry of Banach spaces and topological vector spaces"(ANRF/ECRG/2024/000436 /PMS).

	\section*{Declaration on the use of AI tools}
	The notion of $\varepsilon$-strong Birkhoff-James orthogonality, the $\varepsilon$-Daugavet property, the Daugavet number, the connections between them, and the results on $p$-sums are due to the authors. During the preparation of this work, the authors used Claude (Anthropic) as an assistant for language editing and for discussing proof  simplifications, mainly in the part of Section~3A concerning finite-dimensional spaces (characterization of $\mathcal D(X)=0$ and the density result, which relies on the theorem of Bosznay and Garay \cite{BG86}). All arguments suggested by the tool were checked, verified and, where necessary, corrected by the authors, who take full responsibility for the correctness and content of the paper. The tool is not an author of this work.

	\end{document}